\documentclass[12pt,twoside]{amsart}
\usepackage{amsthm}
\usepackage{verbatim}
\usepackage{amsmath}
\usepackage[T1]{fontenc}
\usepackage{lmodern}

\usepackage{a4wide}

\usepackage[utf8]{inputenc}
\usepackage{microtype}

\usepackage{amssymb,latexsym,bm}
\usepackage{enumerate}
\usepackage[stable]{footmisc}
\usepackage{color}
\usepackage[colorlinks,linkcolor=black,citecolor=black, urlcolor=black]{hyperref}

\def\D{\ensuremath{\mathbb{D}}}
\def\C{\ensuremath{\mathbb{C}}}

\def\X{\ensuremath{\mathcal{X}}}

\makeatletter
\newcommand{\sumprime}{\if@display\sideset{}{'}\sum
            \else\sum'\fi}
\makeatother

\newtheorem{auxlemma}{Lemma}

\newtheorem*{auxprop}{Local Extension Proposition}
\begin{document}

\numberwithin{equation}{section}

\newtheorem{theorem}{Theorem}[section]

\newtheorem{proposition}[theorem]{Proposition}

\newtheorem{conjecture}[theorem]{Conjecture}
\def\theconjecture{\unskip}
\newtheorem{corollary}[theorem]{Corollary}
\newtheorem{lemma}[theorem]{Lemma}
\newtheorem{observation}[theorem]{Observation}

\newtheorem{definition}{Definition}
\numberwithin{definition}{section}
\newtheorem{remark}{Remark}
\def\theremark{\unskip}
\newtheorem{kl}{Key Lemma}
\def\thekl{\unskip}
\newtheorem{question}{Question}
\def\thequestion{\unskip}
\newtheorem{example}{Example}
\def\theexample{\unskip}
\newtheorem{problem}{Problem}

\thanks{Supported by the National Natural Science Foundation of China (Grant No.\ 12271101).}

\address [Bo-Yong Chen] {School of Mathematical Sciences, Fudan University, 200433}
\email{boychen@fudan.edu.cn}

\address [Chen-Wei Yang] {School of Mathematical Sciences, Fudan University, 200433}
\email{23110180045@m.fudan.edu.cn}

\title{
On the Zero-Order Bergman Theory
}

\author{Bo-Yong Chen\quad Chen-Wei Yang}
\date{}

\begin{abstract}
We study the limiting behavior of the $p$-Bergman kernel $K_p$ and metric $B_p$ as $p\downarrow0$. On any bounded domain, we prove that $K_p$ converges locally uniformly to the zero-order Bergman kernel $K_0$ as $p$ tends to zero, {and that $\log K_0$ coincides with the modified plurisubharmonic envelope of the domain}. We also prove that $K_0$ is locally $C^{1,1}$ on bounded pseudoconvex domains. On any bounded domain, plurisubharmonic functions on its envelope of holomorphy yield unique normalized zero-order extremal potentials and associated probability measures, for which we establish reproducing formulas and quantitative stability estimates. These measures define a biholomorphically invariant Hellinger-type distance, which is complete on hyperconvex domains. For bounded planar domains, we further prove that the $p$-Bergman metric has a zero-order limit and express this limit in terms of the potentials of the extremal measures. We also construct a counterexample on an unbounded Hartogs domain to show that pointwise convergence can fail on general unbounded domains, and discuss the obstacles to extending the metric limit to higher dimensions.
\end{abstract}
\maketitle


\section{Introduction}

Let
$\Omega\subset\mathbb{C}^n$
be a domain, not necessarily bounded. For each $p>0$, define the $p$-Bergman space by
\begin{equation}
A^p(\Omega)
=
\left\{
 f\in\mathcal{O}(\Omega):
\|f\|_p^p:= \int_\Omega |f|^p<\infty
\right\}.
\end{equation}
The corresponding $p$-Bergman kernel is
\begin{equation}
K_p(z)
=
\sup\left\{|f(z)|^p: f\in A^p(\Omega),   \int_\Omega |f|^p \le 1\right\}.
\end{equation}
Chen--Zhang \cite{ChenZhang2022} developed a systematic $p$-Bergman theory and surveyed the related literature. Its starting point is the extremal problem
\begin{equation}\label{eq:m_p-extremal}
m_p(z)
=
\inf
\left\{
 \|f\|_p:
 f\in\mathcal{O}(\Omega),\ f(z)=1
\right\}.
\end{equation}
Here $m_p(z)=+\infty$ is allowed. We have the basic identity
\begin{equation}\label{eq:K_pVSm_p}
K_p(z)=m_p(z)^{-p}.
\end{equation}
If $K_p(z)>0$, or equivalently $m_p(z)<\infty$, the extremal problem \eqref{eq:m_p-extremal} admits a minimizer. A function satisfying
\begin{equation}\label{eq:minimizer}
  m_{p,z}\in\mathcal O(\Omega),\quad
  m_{p,z}(z)=1,
  \quad
  \int_\Omega|m_{p,z}|^p\,d V=K_p(z)^{-1}
\end{equation}
is called a $p$-minimizer at $z$. It is unique for $p\ge1$, whereas uniqueness remains open for $0<p<1$. Thus, for each pair $(p,z)$, we allow an arbitrary choice of minimizer.

Define
$$
K_0(z):=\limsup_{p\rightarrow 0} K_p(z).
$$
The function used in \cite{ChenZhang2022} is the upper semicontinuous regularization of $K_0$. For convenience, we call the function $K_0$ defined above the zero-order Bergman kernel. It has the equivalent representation
\begin{equation}\label{eq:K_0-Sup}
K_0(z)=\sup_{p>0} K_p(z).
\end{equation}
This follows by taking powers. Given a nonzero function $f\in A^p(\Omega)$, we have $f_m:=f^m\in A^{p/m}(\Omega)$. Hence
$$
K_{p/m}(z)\ge \frac{|f_m(z)|^{p/m}}{\int_\Omega |f_m|^{p/m}}=\frac{|f(z)|^p}{\int_\Omega |f|^p}.
$$
Taking the supremum over $f$ gives $K_{p/m}(z)\ge K_p(z)$, and therefore $K_0(z)\ge K_p(z)$. The reverse inequality follows directly from the definition, proving \eqref{eq:K_0-Sup}. This representation also shows that $K_0(z)$ is lower semicontinuous.

Historically, Tsuji \cite{Tsuji07a,Tsuji07b} first used the $2/m$-Bergman kernel $K_{2/m}$ of the $m$-th tensor power of the canonical bundle on a compact complex manifold to define the { supercanonical metric} $(\limsup_{m\rightarrow\infty}K_{2/m})^\ast$. This construction depends only on the complex structure. Under suitable positivity assumptions, Berman--Demailly \cite{BD2009} proved that the supercanonical metric is continuous outside an analytic subset. Their work inspired our approach. Whereas the work of Tsuji and Berman--Demailly is primarily concerned with applications in algebraic geometry, we consider domains in $\mathbb C^n$ and study specific analytic properties of the zero-order Bergman kernel and its associated extremal objects, including rates of convergence, local regularity, reproducing formulas, stability of extremal densities, and invariance and completeness of the induced distance. We use the term ``zero-order Bergman kernel'' because $K_0$ has several kernel-like properties, in particular the reproducing property induced by its extremal potentials; see Section~4.

We now state some of our  results, beginning with pointwise convergence.

\begin{theorem}\label{th:Main1}
Let $\Omega$ be a domain in $\mathbb C^n$. Then $K_0(z)=\lim_{p\rightarrow0}K_p(z)$ if either of the following conditions holds:
\begin{enumerate}
\item For each $z\in\Omega$, there exists $p_z>0$ such that $K_p(z)$ has a uniform positive lower bound as $p$ ranges over any closed subinterval of $(0,p_z)$ $($e.g.,  $\Omega$ has finite volume$)$.
\item $n=1$.
\end{enumerate}
\end{theorem}

We also give an unbounded, nonpseudoconvex Hartogs domain in $\mathbb C^2$ on which $K_p$ fails to converge at a point.

The following local uniform convergence theorem is largely inspired by \cite{BD2009}. Let $\Omega\subset\mathbb C^n$ be a domain. Define its plurisubharmonic envelope by
\begin{equation}\label{eq:psh-envelope}
P(z)=P_\Omega(z):=\sup\left\{\varphi(z): \varphi\in {\rm PSH}(\Omega), \int_\Omega e^{\varphi}\le 1\right\}.
\end{equation}
For $z\in\Omega$, also define {modified plurisubharmonic envelope} by
\begin{equation}\label{eq:envelope}
 \widehat P(z)=\widehat{P}_\Omega(z):=\sup\left\{
 \varphi(\iota(z)):\varphi\in\operatorname{PSH}(\widehat\Omega),\
 \int_\Omega e^{\varphi\circ\iota}\,dV\le1
 \right\}.
\end{equation}
Here $\iota:\Omega\longrightarrow\widehat\Omega$ denotes the envelope of holomorphy of $\Omega$.

\begin{theorem}\label{th:Main2}
Let $\Omega\subset \mathbb C^n$ be a bounded domain. Then
$$
\log K_p(z)\longrightarrow\log K_0(z)=\widehat{P}(z)\qquad \text{locally uniformly on }\Omega.
$$
In particular, $K_0$ is continuous.
\end{theorem}

Clearly, $\widehat{P}\le P$, with equality when $\Omega$ is bounded and pseudoconvex. Characterizing the domains for which equality holds is an interesting question in its own right. The following gives a partial answer.

\begin{theorem}\label{th:Main3}
Let $\Omega\subset\mathbb C^n$ be a bounded pseudoconvex domain, $n\ge2$, let $E\subset\Omega$ be a relatively closed pluripolar set, and put $D=\Omega\setminus E$. Then every $u\in\operatorname{PSH}(D)$ admits an extension $\widehat u\in\operatorname{PSH}(\widehat D)$ such that
$$
\widehat u\circ\iota=u.
$$
Consequently,
$
\widehat P_D=P_D
$
on $D$.
\end{theorem}

Our main result is the following $C^{1,1}$ regularity theorem.

\begin{theorem}\label{th:Main4}
Let $\Omega\subset \mathbb C^n$ be a bounded pseudoconvex domain. Then $K_0$ is locally $C^{1,1}$.
\end{theorem}

{Thus $P$ is  also locally $C^{1,1}$.  The proof of Theorem \ref{th:Main4}} relies heavily on a new theory of zero-order extremal potentials, which we briefly describe as follows. Let $\Omega\subset\mathbb C^n$ be an arbitrary bounded domain, and write
$$
 \mathcal P_{\mathrm{ext}}(\Omega)
 :=\{u\circ\iota:u\in\operatorname{PSH}(\widehat\Omega)\}
 \subset\operatorname{PSH}(\Omega).
$$
A basic result is the existence and uniqueness of an extremal function for the problem defining $\widehat{P}$. Namely, for each $z\in\Omega$, there is a unique function
$
  M_{0,z}\in \mathcal P_{\mathrm{ext}}(\Omega)
$
satisfying
$
  \int_\Omega e^{M_{0,z}}=1
 $
and
 $
  M_{0,z}(z)=\widehat P(z).
$
We call $M_{0,z}$ the zero-order maximizing potential at $z$. This contrasts with the extremal problem defining $K_p$, for which uniqueness remains open when $0<p<1$. Thus,
$$
  \,d\mu_z(w):=e^{M_{0,z}(w)}\,d V(w)
$$
defines a probability measure on $\Omega$. We prove the submean-value inequalities
$$
    \varphi(z)\le\int_\Omega \varphi\,d\mu_z,\qquad \varphi\in\mathcal P_{\mathrm{ext}}(\Omega)\cap L^\infty(\Omega),
 $$
$$
  e^{\varphi(z)}\le \int_\Omega e^{\varphi}\,d\mu_z,\qquad \varphi\in\mathcal P_{\mathrm{ext}}(\Omega),
$$
as well as the reproducing property
$$
    h(z)=\int_\Omega h\,d\mu_z,
 $$
whenever $h$ is bounded on $\Omega$ and is the restriction of a pluriharmonic function on $\widehat\Omega$. A surprising feature is the following.

  \begin{theorem}\label{th:Main5}
  Let $\Omega\subset \mathbb C^n$ be a bounded pseudoconvex domain. Then, for every $z\in \Omega$, $M_{0,z}$ is pluriharmonic in a neighborhood of $z$.
  \end{theorem}

The proof is also unexpected: the Berndtsson--P\u aun $L^p$ version of the Ohsawa--Takegoshi extension theorem plays a key role. On general bounded domains, global pluriharmonicity can fail, as shown by a counterexample in complex dimension two. The question remains open for planar domains. {The proof of Theorem~\ref{th:Main4} also relies heavily on Theorem~\ref{th:Main5}}.

The probability measures $d\mu_z$ induce the following Hellinger-type distance:
$$
  d_H(z,w)
  :=
 \left[ \int_\Omega
  \left (
    e^{M_{0,z}/2}-e^{M_{0,w}/2}
  \right )^2\right]^{1/2}.
$$
This is a biholomorphically invariant distance on bounded domains. Moreover, we have the following result.

\begin{theorem}\label{th:Main6}
On a bounded hyperconvex domain, $d_H$ is complete.
\end{theorem}

We also study the asymptotic behavior as $p\to 0$ of the $p$-Bergman metric on bounded domains,
\begin{equation}\label{eq:metric-definition}
 B_p(z;X)=K_p(z)^{-1/p}
 \sup_{\substack{f\in A^p(\Omega)\\f(z)=0,\ \|f\|_p=1}}|Xf(z)|
\end{equation}
(see \cite{ChenZhang2022}).
For compact complex manifolds, Yau \cite{Yau08} first proposed studying the asymptotic behavior of $B_{2/m}(z;X)$ as $m\to \infty$ and its relation to K\"ahler--Einstein metrics. We prove the following.

\begin{theorem}\label{th:Main7}
Let $\Omega\subset\mathbb C$ be an arbitrary bounded domain. Define
$$
 B_0(z;X)={B_{0,\Omega}(z;X)
:=|X|\exp\left(-\int_\Omega\log|w-z|\,d\mu_z(w)\right).}
$$
Then $B_0(z;X)$ is finite and strictly positive for $X\ne0$, and
$
 B_{p}(z;X)
 $
converges locally uniformly to $B_{0}(z;X)$.
\end{theorem}

The paper is organized as follows. Section~2 treats pointwise convergence and gives a counterexample on an unbounded domain. Section~3 uses plurisubharmonic envelopes to establish local uniform convergence and error estimates on bounded domains, and proves the envelope identity for complements of closed pluripolar sets. Section~4 develops the theory of zero-order extremal potentials, reproducing formulas, quantitative stability, and the Hellinger-type distance. Section~5 proves local $C^{1,1}$ regularity of the zero-order kernel on bounded pseudoconvex domains. Section~6 studies the zero-order limit of the $p$-Bergman metric, proves the result for planar domains, and explains the main difficulties in higher dimensions. The appendix contains the proof of Theorem~\ref{th:pluripolar} and the constructions and proofs of the counterexamples.

\section{Pointwise Convergence}
\subsection{Basic Properties of the $p$-Bergman Kernel}

Recall Bergman's inequality
$$
|f(z)|^p\le \frac{n!}{\pi^n \delta_\Omega(z)^{2n}}\int_\Omega |f|^p,
$$
which immediately gives
\begin{equation}\label{eq:K_pUpper}
K_p(z)\le \frac{n!}{\pi^n} \delta_\Omega(z)^{-2n}.
\end{equation}

\begin{lemma}[See \cite{ChenZhang2022}]
For $p,q>0$, set
\begin{equation}
r=\frac{pq}{p+q},
\qquad\text{that is,}\qquad
\frac{1}{r}=\frac{1}{p}+\frac{1}{q}.
\end{equation}
Then
\begin{equation}\label{eq:pqr}
m_r(z)
\leq
m_p(z)m_q(z).
\end{equation}
\end{lemma}

\begin{proof}
By \eqref{eq:K_pVSm_p} and \eqref{eq:K_pUpper},
$$
m_p(z)\ge \left(\frac{\pi^n}{n!}\right)^{1/p}\delta_\Omega(z)^{2n/p}>0.
$$
Thus, if at least one of $m_p(z),m_q(z)$ equals $+\infty$, then \eqref{eq:pqr} is immediate. We may therefore assume that both $m_p(z)$ and $m_q(z)$ are finite. Choose $\{f_j\}\subset A^p(\Omega)$ and $\{g_j\}\subset A^q(\Omega)$ such that $f_j(z)=1=g_j(z)$ and
$$
\|f_j\|_p\to m_p(z),\quad \|g_j\|_q\to m_q(z).
$$
Put $h_j=f_jg_j$. Then $h_j\in\mathcal O(\Omega)$ and $h_j(z)=1$. By H\"older's inequality,
$$
m_r(z) \le \|h_j\|_r \le \|f_j\|_p\|g_j\|_q\to m_p(z)m_q(z).
$$ 
\end{proof}

Setting
$
p=\frac{1}{t},
\
q=\frac{1}{s},
$
we obtain
$$
r
=
\frac{pq}{p+q}
=
\frac{1}{t+s}.
$$
Put $\mathfrak m_t(z)=\log m_{1/t}(z)$. By \eqref{eq:pqr}, this family is subadditive in the parameter:
\begin{equation}\label{eq:subadd}
\mathfrak m_{t+s}(z)\le  \mathfrak m_t(z)+\mathfrak m_s(z).
\end{equation}

\subsection{A Fekete-Type Lemma for a Continuous Parameter}

\begin{lemma}\label{lm:fekete}
Let $\Omega\subset\mathbb C^n$ be a domain, and let $T>0$.
Suppose that
\begin{equation}
A:(T,\infty)\longrightarrow\mathbb{R}
\end{equation}
satisfies the following conditions:
\begin{enumerate}
\item[$(i)$] Subadditivity:
\begin{equation}
A(t+s)\leq A(t)+A(s),
\qquad t,s>T.
\end{equation}
\item[$(ii)$]
$
A(t)
$
is bounded above on every compact subinterval of $(T,\infty)$.
\end{enumerate}
Then
\begin{equation}\label{eq:tail-fekete}
    \lim_{t\to+\infty}\frac{A(t)}{t}
    =\inf_{a>T}\frac{A(a)}{a}.
\end{equation}
\end{lemma}

\begin{proof}
Put
$L_T:=\inf_{a>T}\frac{A(a)}{a}.$
For every $t>T$, the definition of the infimum gives
$\frac{A(t)}t\geq L_T.$
Thus
\begin{equation}\label{eq:tail-liminf}
    \liminf_{t\to+\infty}\frac{A(t)}t\geq L_T.
\end{equation}

We now prove the reverse inequality. Fix $a>T$ and choose $R>T$. For all sufficiently large $t$,
set
$n:=\left\lfloor\frac{t-R}{a}\right\rfloor,
    \
    \rho:=t-na.$
Then
$R\leq\rho<R+a.$
Subadditivity gives
$$
A(t)=A(na+\rho)
    \leq nA(a)+A(\rho).
    $$
By condition $(ii)$,
$C_{R,a}:=
    \sup_{R\leq s\leq R+a}A(s)<+\infty,$
and hence
$$
A(t)\leq nA(a)+C_{R,a}.
$$
Dividing by $t=na+\rho$ and letting $t\to+\infty$, we obtain
$$
\limsup_{t\to+\infty}\frac{A(t)}t
    \leq\frac{A(a)}a.
    $$
Taking the infimum over all $a>T$, we obtain
$\limsup_{t\to+\infty}\frac{A(t)}t\leq L_T.$
Therefore
$$
\lim_{t\to+\infty}\frac{A(t)}t
    =\inf_{a>T}\frac{A(a)}a.
    $$
\end{proof}

\subsection{The Pointwise Convergence Theorem}

\begin{theorem}\label{th:Pointwise}
Let $\Omega$ be a domain in $\mathbb C^n$. Suppose that, for every $z\in\Omega$, there exists $p_z>0$ such that $K_p(z)$ has a uniform positive lower bound as $p$ ranges over any closed subinterval of $(0,p_z)$. Then $K_0(z)=\lim_{p\rightarrow0}K_p(z)$.
\end{theorem}

\begin{corollary}\label{cor:Pointwise1}
If $\Omega$ has finite volume $|\Omega|$, then, for every
$z\in\Omega$, $K_0(z)=\lim_{p\rightarrow 0} K_p(z)$.  
\end{corollary}

\begin{proof}
This follows from the elementary lower bound $K_p(z)\ge1/|\Omega|$.
\end{proof}

\begin{proof}[Proof of Theorem~\ref{th:Pointwise}]
Fix $z\in\Omega$ and define
$$
A(t)
=
 \mathfrak m_{t}(z).
$$
By \eqref{eq:subadd}, $A$ satisfies
$$
A(t+s)
\leq
A(t)+A(s).
$$

On the other hand, the assumption that $K_p(z)$ has a uniform positive lower bound on every closed subinterval of $(0,p_z)$ implies that $A(t)$ is bounded above on every closed subinterval of $(1/p_z,\infty)$.
Thus, by Lemma~\ref{lm:fekete},
$$
\lim_{t\to\infty}\frac{A(t)}{t}
=
\inf_{a>1/p_z}\frac{A(a)}{a}.
$$
Note that
$$
\frac{A(t)}{t}
=
\log m_{1/t}(z)^{1/t} = -\log K_{1/t}(z).
$$
Set
$
p=\frac{1}{t}.
$
Then $t\to\infty$ is equivalent to $p\to0^+$. Hence the limit
$$
\lim_{p\to0^+}K_p(z)
=
\sup_{0<p<p_z}K_p(z)
$$
exists and is finite, and therefore $K_0(z)=\lim_{p\to0^+}K_p(z)$.
\end{proof}

\begin{theorem}\label{th:Pointwise2}
If $\Omega\subset\mathbb C$ is a domain, then, for every
$z\in\Omega$, $K_0(z)=\lim_{p\rightarrow 0} K_p(z)$.  
\end{theorem}

\begin{proof}
It is easy to verify that, if $\Omega$ is $\mathbb C$ or the punctured plane $\mathbb C^\ast$, then $A^p(\Omega)=\{0\}$ for $p>0$. Thus $K_p(z)=0$, and hence
$
\lim_{p\to 0} K_p(z)=0.
$
We may therefore assume that
$$
\Omega\subset \mathbb C\setminus \{b,c\},
$$
where $b,c$ are distinct complex numbers. For simplicity, take $b=0,c=1$. The $p$-Bergman kernel of $\Omega$ is no smaller than the $p$-Bergman kernel of $\mathbb C\setminus\{0,1\}$. By Theorem~\ref{th:Pointwise}, it suffices to prove that the $p$-Bergman kernel of $\mathbb C\setminus\{0,1\}$, still denoted by $K_p(z)$, has a uniform positive lower bound on every closed subinterval of $(0,1/2)$.

Consider the test functions
$$
f_{k,l}(w)
    :=\frac{1}{w^k(w-1)^l},
    $$
where $k,l$ are positive integers.
Their behavior near the three possible sources of nonintegrability is given by
\begin{align*}
    |f_{k,l}(w)|^p&\asymp |w|^{-kp},
    & w\to0,\\
    |f_{k,l}(w)|^p&\asymp |w-1|^{-lp},
    & w\to1,\\
    |f_{k,l}(w)|^p&\asymp |w|^{-(k+l)p},
    & w\to\infty.
\end{align*}
Thus the conditions
\begin{equation}\label{eq:k-l-condition}
    kp<2,
    \qquad
    lp<2,
    \qquad
    (k+l)p>2,
\end{equation}
ensure that $f_{k,l}\in A^p(\Omega)$.

If $0<p<1/2$, then
$q:=\frac{2}{p}>4.$
We may choose
$k=\lfloor q\rfloor-1,
    \
    l=3.$
In this case,
$$
k\le q-1 <q, \quad  l<q-1<q,\quad  k+l>q+1>q. 
$$ 
Therefore, the estimate
$$
K_p(z)\ge \frac{|f_{k,l}(z)|^p}{\|f_{k,l}\|_p^p}
$$
gives a uniform positive lower bound on every closed subinterval of $(0,1/2)$. Indeed, the uniform margin in the integrability conditions on a compact parameter interval, together with the fact that $k$ takes only finitely many values, ensures this uniform lower bound.
\end{proof}

A natural question is whether this pointwise convergence holds on every domain $\Omega\subset\mathbb C^n$ when $n\ge2$. In the next subsection, we construct an unbounded Hartogs domain in dimension two that gives a negative answer.

\subsection{A Counterexample on an Unbounded Hartogs Domain}

For $r>0$, define
\begin{equation}\label{eq:rho}
 \rho(r)^2:=\frac{r^{-3}}{1+(\log r)^2},
\end{equation}
and consider the following Hartogs domain in $\mathbb C^2$:
\begin{equation}\label{eq:Omega-star}
 \Omega_*
 :=\left\{(z,w)\in\mathbb C^*\times\mathbb C:
 |w|<\rho(|z|)\right\}.
\end{equation}
Since $\rho$ is continuous and strictly positive on $(0,\infty)$, the set $\Omega_*$ is a domain. Put
\[
 o:=(1,0)\in\Omega_*.
\]

\begin{theorem}\label{thm:counterexample}
For the domain $\Omega_*$ and the point $o=(1,0)$, we have
$$
 K_p(o)=0,\quad
 p\notin\left\{1,\frac12,\frac13,\ldots\right\},
 $$
 $$
 K_{1/m}(o)\ge \frac1{2\pi^3},
 \quad m\in\mathbb N.
$$
Consequently, the limit
$
 \lim_{p\to0^+}K_p(o)
$
does not exist.
\end{theorem}

For $F\in A^p(\Omega_*)$, define
\[
 f(z):=F(z,0),\qquad z\in\mathbb C^*.
\]
For each fixed $z\in\mathbb C^*$, the function $w\mapsto F(z,w)$ is holomorphic on the disc $|w|<\rho(|z|)$. Since $|F(z,\cdot)|^p$ is subharmonic, the submean-value inequality on this disc gives
\[
 |F(z,0)|^p
 \le \frac1{\pi\rho(|z|)^2}
 \int_{|w|<\rho(|z|)}|F(z,w)|^p\,  d A(w).
\]
Multiplying by $\pi\rho(|z|)^2$ and integrating over $z\in\mathbb C^*$, we obtain
\begin{equation}\label{eq:slice-estimate}
 \pi\int_{\mathbb C^*}|f(z)|^p\rho(|z|)^2\,d A(z)
 \le \int_{\Omega_*}|F|^p<\infty.
\end{equation}
Thus the restriction of every function in $A^p(\Omega_*)$ to the central slice belongs to the weighted space
\begin{equation}\label{eq:weighted-space}
 \left\{f\in\mathcal O (\mathbb C^*):
 \int_{\mathbb C^*}|f(z)|^p
 \frac{|z|^{-3}}{1+(\log|z|)^2}\,d A(z)<\infty
 \right\}.
\end{equation}

The following lemma is the key to the construction of the counterexample.

\begin{lemma}[Weighted Laurent rigidity]\label{lem:laurent-rigidity}
Suppose that $p>0$, $f\in\mathcal O(\mathbb C^*)$, and
\begin{equation}\label{eq:weighted-integrability}
 I_p(f):=
 \int_{\mathbb C^*}|f(z)|^p
 \frac{|z|^{-3}}{1+(\log|z|)^2}\,  d A(z)<\infty.
\end{equation}
Then:
\begin{enumerate}
\item If $p\ne1/m$ for every $m\in\mathbb N$, then $f\equiv0$.
\item If $p=1/m$, then there exists $a\in\mathbb C$ such that $f(z)=az^m$.
\end{enumerate}
\end{lemma}

\begin{proof}
Expand $f$ in a Laurent series:
\[
 f(z)=\sum_{k\in\mathbb Z}a_kz^k.
\]
Fix $r>0$. For every $|\xi|=r$, the disc $B(\xi,r/4)$ is contained in the annulus
\[
 \left\{\zeta:\frac r2<|\zeta|<2r\right\}.
\]
By the subharmonicity of $|f|^p$, there exists a constant $C>0$, independent of $r$, such that
\begin{equation}\label{eq:sup-annulus}
 \sup_{|\xi|=r}|f(\xi)|^p
 \le \frac C{r^2}
 \int_{r/2<|\zeta|<2r}|f(\zeta)|^p\,  d A(\zeta).
\end{equation}
On the other hand, the Cauchy coefficient formula gives
\[
 |a_k|r^k\le \sup_{|\xi|=r}|f(\xi)|,
\]
and hence
\begin{equation}\label{eq:coefficient-annulus}
 |a_k|^p r^{kp}
 \le \frac C{r^2}
 \int_{r/2<|\zeta|<2r}|f(\zeta)|^p\, d A(\zeta).
\end{equation}

Multiply \eqref{eq:coefficient-annulus} by $r\rho(r)^2\,dr$ and integrate over $(0,\infty)$. When $r/s\in[1/2,2]$, the weights $\rho(r)^2$ and $\rho(s)^2$ are comparable, with comparison constants independent of $r,s$. Thus, by Fubini's theorem,
\begin{equation}\label{eq:moment-bound}
 |a_k|^p\int_0^\infty r^{kp+1}\rho(r)^2\,  d r
 \le C' I_p(f)<\infty.
\end{equation}
Therefore, whenever $a_k\ne0$, we must have
\begin{equation}\label{eq:moment-finite}
 \int_0^\infty r^{kp+1}\rho(r)^2\,  d r<\infty.
\end{equation}
By \eqref{eq:rho}, the integral on the left equals
\[
 \int_0^\infty
 \frac{r^{kp-2}}{1+(\log r)^2}\,d r.
\]
Putting $t=\log r$, we have $r=e^t$ and $dr=e^t\,dt$, so
\begin{equation}\label{eq:critical-integral}
 \int_0^\infty
 \frac{r^{kp-2}}{1+(\log r)^2}\, d r
 =\int_{-\infty}^{+\infty}
 \frac{e^{(kp-1)t}}{1+t^2}\,  d t.
\end{equation}
If $kp-1>0$, the integral diverges as $t\to+\infty$; if $kp-1<0$, it diverges as $t\to-\infty$. Only when $kp=1$ does it reduce to the convergent integral
\[
 \int_{-\infty}^{+\infty}\frac{\,d t}{1+t^2}=\pi.
\]
Hence
\begin{equation}\label{eq:kp-one}
 a_k\ne0\quad\Longrightarrow\quad kp=1.
\end{equation}
Since $k\in\mathbb Z$ and $p>0$, the condition $kp=1$ is equivalent to $k=m\in\mathbb N$ and $p=1/m$. Thus, for nonexceptional parameters, all Laurent coefficients vanish; for an exceptional parameter $p=1/m$, only $a_m$ can be nonzero. This proves the lemma.
\end{proof}

\begin{proof}[Proof of Theorem~\ref{thm:counterexample}]
First suppose that
\[
 p\notin\left\{1,\frac12,\frac13,\ldots\right\}.
\]
Take any $F\in A^p(\Omega_*)$. By \eqref{eq:slice-estimate}, the function $f(z)=F(z,0)$ satisfies the weighted integrability condition in Lemma~\ref{lem:laurent-rigidity}, and hence $f\equiv0$. In particular,
\[
 F(o)=F(1,0)=f(1)=0.
\]
This holds for every $F\in A^p(\Omega_*)$, so
$
 K_p(o)=0.
$

Now let $p=1/m$, where $m\in\mathbb N$, and take the test function
\[
 F_m(z,w):=z^m.
\]
This function is holomorphic on $\Omega_*$ and satisfies $F_m(o)=1$. Integrating first with respect to $w$ and then using polar coordinates in $z$, we obtain
\begin{eqnarray*}
 \int_{\Omega_*}|F_m|^{1/m}
 &= & \int_{\mathbb C^*}|z|\,\pi\rho(|z|)^2\,d A(z)\\
 &= & 2\pi^2\int_0^\infty r^2\rho(r)^2\,d r\\
 &=& 2\pi^2\int_0^\infty
   \frac{\,d r}{r\,[1+(\log r)^2]}\\
 &=&2\pi^2\int_{-\infty}^{+\infty}
   \frac{\,d t}{1+t^2}\\
 &=&2\pi^3.
\end{eqnarray*}
By the extremal definition of the $p$-Bergman kernel,
\[
 K_{1/m}(o)
 \ge
 \frac{|F_m(o)|^{1/m}}
      {\displaystyle\int_{\Omega_*}|F_m|^{1/m}}
 =\frac1{2\pi^3}.
\]
This shows that $\lim_{p\to0+}K_p(o)$ does not exist.
\end{proof}

This particular Hartogs domain is not pseudoconvex. Indeed, write
\[
 |w|<e^{-\varphi(z)},
 \qquad
 \varphi(z)
 =\frac32\log|z|+\frac12\log\!\left(1+(\log|z|)^2\right),
\]
and put $\lambda(t)=\frac32t+\frac12\log(1+t^2)$. Then
$
\varphi(z)=\lambda(\log |z|). 
$
Note that
\[
\lambda''(t) 
 =\frac{1-t^2}{(1+t^2)^2}
\]
changes sign. Consequently, the identity
\begin{eqnarray*}
\frac{\partial^2 \varphi}{\partial z\partial \bar{z}} &  = & \lambda'(t) \frac{\partial^2 \log |z|}{\partial z\partial \bar{z}} 
+ \lambda''(t) \left|\frac{\partial \log |z|}{\partial z}\right|^2\\
& = & \lambda''(t) \left|\frac{\partial \log |z|}{\partial z}\right|^2,\quad t=\log |z|
\end{eqnarray*}
shows that $\varphi$ is not subharmonic, and hence $\Omega_*$ is not pseudoconvex.

This leads to the following question.

\begin{question}
Does there exist an unbounded pseudoconvex domain in $\mathbb C^2$ such that $\lim_{p\to0+}K_p(z)$ fails to exist at some point $z$?
\end{question}

\section{Local Uniform Convergence}

\subsection{Bounded Complete K\"ahler Domains}

\begin{theorem}\label{th:CK}
Let $\Omega\subset\mathbb C^n$ be a bounded complete K\"ahler domain. There exists a constant $C>0$, depending only on $n$ and ${\rm diam}(\Omega)$, such that, for all $0<p<2$ and $z\in\Omega$,
\begin{equation}\label{eq:DA1}
\left(1-\frac{p}2\right)P(z) -\frac{p}2 \log C  \le \log K_{p}(z) \le P(z).
\end{equation}
Here $P$ is defined by \eqref{eq:psh-envelope}.
\end{theorem}

\begin{proof}
The idea  comes from \cite{BD2009}.
The upper bound is elementary.
Let $f\in A^p(\Omega)$ satisfy $\|f\|_p=1$. Then $\varphi_f:=p\log|f|\in{\rm PSH}(\Omega)$ and $\int_\Omega e^{\varphi_f}=1$, so
$$
P(z)\ge p \log |f(z)|.
$$ 
The supremum of the right-hand side over $f$ is $\log K_p(z)$, which gives the upper bound.

We now prove the lower bound. Let $\varphi\in{\rm PSH}(\Omega)$ satisfy $\int_\Omega e^\varphi\le1$, and fix $z\in\Omega$ and $0<p<2$. By the Ohsawa--Takegoshi point extension theorem on complete K\"ahler domains (see \cite[Theorem~1.3]{CWW2015}), there exists $f_p\in\mathcal O(\Omega)$ such that $f_p(z)=1$ and
$$
\int_\Omega |f_p|^2 e^{-(\frac2p-1)\varphi} \le C e^{-(\frac2p-1)\varphi(z)}.
$$
Here $C$ depends only on $n$ and the diameter of $\Omega$. Applying H\"older's inequality with exponents $\frac2p$ and $\frac2{2-p}$, we obtain
\begin{eqnarray*}
\int_\Omega |f_p|^{p} & = & \int_\Omega \left(|f_p|^2 e^{-(\frac2p-1)\varphi}\right)^{p/2} e^{(2-p)\varphi/2} \\
& \le & \left[\int_\Omega |f_p|^2 e^{-(\frac2p-1)\varphi} \right]^{p/2} \left[\int_\Omega e^\varphi\right]^{(2-p)/2}\\
& \le & C^{p/2} e^{-(1-p/2)\varphi(z)}.
\end{eqnarray*}
Therefore
\begin{eqnarray*}
\log K_{p}(z) & \ge & \log |f_p(z)|^{p}-\log \|f_p\|_{p}^{p}\\
& \ge & \left(1-\frac{p}2\right)\varphi(z) -\frac{p}2\cdot {\log C}.
\end{eqnarray*}
Taking the supremum over $\varphi$ proves the assertion.
\end{proof}

We already know that $\log K_p$ converges pointwise to $\log K_0$. Thus $\log K_0=P$, and we obtain the following result.

\begin{theorem}\label{th:Unif-CK}
Let $\Omega\subset\mathbb C^n$ be a bounded complete K\"ahler domain, and let $S\subset\Omega$ be compact. There exists a constant $C>0$, depending only on $n,S,\Omega$, such that, for all $0<p<2$ and $z\in S$,
$$
|\log K_{p}(z)-\log K_0(z)|\le C p.
$$
In particular, $\log K_0$
is continuous and plurisubharmonic.
\end{theorem}

{On the other hand, we have}

\begin{proposition}[Discontinuity of the zero-order kernel on an unbounded domain]\label{r9:counter33}
There exists an unbounded domain $\Omega\subset\C^2$ containing the unit bidisc such that
\[
 K_{0,\Omega}(0,0)=0,\qquad
 K_{0,\Omega}(-r,0)\ge\frac1{e\pi(\pi+2)}\quad(0<r<1).
\]
Thus $K_{0,\Omega}$ is discontinuous at the interior point $(0,0)$.
\end{proposition}

The proof of Proposition~\ref{r9:counter33} {will be given in Appendix}.

\subsection{General Bounded Domains}
Let $\Omega\subset\mathbb C^n$ be a bounded domain, and let
\[
 (\widehat\Omega,\varpi,\iota)
\]
be its envelope of holomorphy: $\widehat\Omega$ is a connected Stein manifold,
$\varpi:\widehat\Omega\to\mathbb C^n$ is locally biholomorphic, and
$\iota:\Omega\hookrightarrow\widehat\Omega$ is a holomorphic embedding satisfying
\[
 \varpi\circ\iota=\operatorname{id}_\Omega,
\]
and the restriction map
\[
 \iota^*:\mathcal{O}(\widehat\Omega)\longrightarrow\mathcal{O}(\Omega)
\]
is an isomorphism. Thus every $f\in\mathcal O(\Omega)$ has a unique extension
$\widehat f\in\mathcal O(\widehat\Omega)$ satisfying
$\widehat f\circ\iota=f$. We use the standard realization of the envelope of holomorphy as an unramified Stein Riemann domain; we neither require $\varpi$ to be injective nor identify $\widehat\Omega$ with a domain in $\mathbb C^n$.

Let $H^\infty$ denote the space of bounded holomorphic functions.
\begin{lemma}\label{lem:bounded}
If $f\in H^\infty(\Omega)$, then
\[
 \widehat f\in H^\infty(\widehat\Omega),\qquad
 \|\widehat f\|_{L^\infty(\widehat\Omega)}
 =\|f\|_{L^\infty(\Omega)}.
\]
\end{lemma}
\begin{proof}
For every $a\in\mathbb C$ satisfying $|a|>\|f\|_\infty$, we have
$g=(f-a)^{-1}\in\mathcal O(\Omega)$. Extend both $f$ and $g$.
By the identity theorem,
\[
 (\widehat f-a)\widehat g\equiv1\quad\text{on }\widehat\Omega.
\]
Thus $a\notin\widehat f(\widehat\Omega)$.
Since $a$ is arbitrary, $\|\widehat f\|_\infty\le\|f\|_\infty$.
Restricting to $\iota(\Omega)$ gives the reverse inequality.
\end{proof}

After a translation, we may assume that $0\in\Omega$. Set $R=\operatorname{diam}\Omega$.
The coordinate function $\zeta_j$ extends to the projection component $\varpi_j$. Thus Lemma~\ref{lem:bounded} gives
\[
 \psi:=\sum_{j=1}^n|\varpi_j|^2\le nR^2.
\]
Since $\varpi$ is locally biholomorphic,
\begin{equation}\label{eq:omega}
 \omega_0:=\frac{i}{2}\sum_{j=1}^n d\varpi_j\wedge d\overline{\varpi_j}
 =\frac{i}{2}\partial\bar\partial\psi
\end{equation}
is a smooth K\"ahler form on $\widehat\Omega$, so $\psi$ is strictly plurisubharmonic.
Moreover,
\begin{equation}\label{eq:theta}
 \Theta:=d\varpi_1\wedge\cdots\wedge d\varpi_n,
 \qquad
 dV_\varpi:=\frac{i^{n^2}}{2^n}\Theta\wedge\overline\Theta
\end{equation}
are, respectively, a globally defined nowhere vanishing holomorphic form of top degree and a smooth positive volume form, and
\[
 \iota^*\Theta=d\zeta_1\wedge\cdots\wedge d\zeta_n,
 \qquad \iota^*dV_\varpi=dV.
\]

Using constant functions as admissible functions and applying the local submean-value inequality, we obtain the following lower and upper bounds, respectively:
\begin{equation}\label{eq:envelope-bounds}
 -\log|\Omega|\le\widehat P(z),\qquad
 e^{\widehat P(z)}\le\frac{n!}{\pi^n\delta_\Omega(z)^{2n}},
 \quad \delta_\Omega(z)=\operatorname{dist}(z,\partial\Omega).
\end{equation}

\begin{theorem}\label{thm:comparison}
Let $S\subset\Omega$ be a nonempty compact subset, and set
\[
 d_S=\operatorname{dist}(S,\partial\Omega),\qquad r=\frac{d_S}{2}.
\]
There exist a constant $C_n\ge1$ depending only on $n$ and a constant $C_0>0$ determined by a fixed cutoff function
such that, with
\begin{equation}\label{eq:extension-constant}
 C_{\mathrm{ext}}
 =C_n r^{2n-2}(1+r^2)
 \exp\left(2n^2\left(\frac{C_0}{r^2}+1\right)R^2\right),
\end{equation}
we have, for all $z\in S$ and $0<p<2$,
\begin{equation}\label{eq:comparison}
 \displaystyle
 \left(1-\frac p2\right)\widehat P(z)
 -\frac p2\log C_{\mathrm{ext}}
 \le\log K_p(z)\le\widehat P(z).
\end{equation}
Here $\widehat{P}$ is defined by \eqref{eq:envelope}.
\end{theorem}

\begin{proof}
We first prove the upper bound.
If $f\in A^p(\Omega)$ and $\int_\Omega|f|^p=1$, then
$p\log|\widehat f|\in\operatorname{PSH}(\widehat\Omega)$ and
\[
 \int_\Omega\exp\bigl(p\log|\widehat f\circ\iota|\bigr)=1.
\]
Thus $p\log|f(z)|\le\widehat P(z)$; taking the supremum gives the right-hand inequality.

Fix an admissible potential $\varphi\in\operatorname{PSH}(\widehat\Omega)$ and assume that
$\varphi(\iota(z))> -\infty$.
Admissible functions taking the value $-\infty$ at this point may be omitted when taking the supremum.
Set
$$
 q =\frac2p-1>0,\quad x=\iota(z),\quad B=B(z,r).
$$
By the Ohsawa--Takegoshi point extension theorem on balls and a change of scale, there exists $f\in\mathcal O(B)$
such that $f(z)=1$ and
\begin{equation}\label{eq:local-extension}
 \int_B|f|^2e^{-q\varphi\circ\iota}
 \le C_n r^{2n}e^{-q\varphi(x)}.
\end{equation}

Fix $\chi\in C^\infty([0,\infty))$ satisfying
\[
 0\le\chi\le1,\qquad
 \chi(t)=1\ (t\le1/2),\qquad
 \chi(t)=0\ (t\ge3/4).
\]
Define on $\widehat\Omega$
\[
 \kappa_x(y)=
 \begin{cases}
 \displaystyle
 \chi\left(\frac{|\zeta-z|}{r}\right)
 \log\frac{|\zeta-z|}{r},&y=\iota(\zeta),\ \zeta\in B,\\[2mm]
 0,&y\notin\iota(B).
 \end{cases}
\]
We can choose $C_0>0$ such that
\[
 i\partial\bar\partial \kappa_x
 \ge-\frac{C_0}{r^2}\,i\partial\bar\partial\psi
\]
in the sense of currents.
Set
\begin{equation}\label{eq:Psi}
 A=\frac{C_0}{r^2}+1,\qquad \Psi_x=\kappa_x+A\psi.
\end{equation}
Then
\begin{equation}\label{eq:weight-properties}
 i\partial\bar\partial\Psi_x\ge i\partial\bar\partial\psi=2\omega_0,
 \qquad
 \Psi_x\le A nR^2.
\end{equation}
The first inequality shows that $\Psi_x\in\operatorname{PSH}(\widehat\Omega)$; the second uses
$\kappa_x\le0$.

Define the form of top degree on $\iota(B)$ by
\[
 v_x=f(\zeta)\chi\left(\frac{|\zeta-z|}{r}\right)\Theta,
 \qquad y=\iota(\zeta),
\]
and extend it by zero outside this local sheet.
This is a smooth compactly supported $(n,0)$-form, and the support of $\bar\partial v_x$ is contained in
\[
 \iota\bigl(\{\zeta:r/2\le|\zeta-z|\le3r/4\}\bigr).
\]
Choose the weight
\[
 \Phi=q\varphi+2n\Psi_x.
\]
By \eqref{eq:weight-properties},
$i\partial\bar\partial\Phi\ge4n\omega_0$.
The $L^2$ existence theorem for forms of top degree with plurisubharmonic weights on Stein manifolds (see \cite{DemaillyBook}) gives
an $(n,0)$-form $u$ satisfying
\[
 \bar\partial u=\bar\partial v_x
\]
and
\begin{equation}\label{eq:L2}
 \frac{i^{n^2}}{2^n}\int_{\widehat\Omega}u\wedge\overline u\,e^{-\Phi}
 \le C_n\int_B|f|^2
 \left|\bar\partial\chi\left(\frac{|\zeta-z|}{r}\right)\right|^2
 e^{-q\varphi\circ\iota-2n\Psi_x\circ\iota}.
\end{equation}
The norm of the derivative on the right-hand side is computed with respect to the Euclidean metric.

On the support of $\bar\partial\chi$, we have $\kappa_x\ge-\log2$ and $\psi\ge0$, so
\[
 e^{-2n\Psi_x}\le2^{2n}.
\]
Using $|\bar\partial\chi(|\zeta-z|/r)|\le C/r$ together with
\eqref{eq:local-extension}, we obtain
\begin{equation}\label{eq:u-estimate}
 \frac{i^{n^2}}{2^n}\int_{\widehat\Omega}u\wedge\overline u\,
 e^{-q\varphi-2n\Psi_x}
 \le C_n r^{2n-2}e^{-q\varphi(x)}.
\end{equation}
It follows that $u(x)=0$.
Now set
\[
 s=v_x-u.
\]
Then $s$ is a holomorphic form of top degree on $\widehat\Omega$, with $s(x)=\Theta(x)$.
Since $\Theta$ is globally nowhere vanishing, we can write
\[
 s=\widehat F\Theta,\qquad \widehat F\in\mathcal{O}(\widehat\Omega).
\]
Let $F=\widehat F\circ\iota$. Then $F\in\mathcal O(\Omega)$, $F(z)=1$, and
\[
 \iota^*s=F\,d\zeta_1\wedge\cdots\wedge d\zeta_n.
\]
By $2n\Psi_x\le2n^2AR^2$ and \eqref{eq:u-estimate},
\[
 \frac{i^{n^2}}{2^n}\int_{\widehat\Omega}u\wedge\overline u\,e^{-q\varphi}
 \le C_n r^{2n-2}e^{2n^2AR^2}e^{-q\varphi(x)}.
\]
Combining $s=v_x-u$, $|s|^2\le2|v_x|^2+2|u|^2$, and the local estimate, and increasing a constant depending only on $n$,
we obtain
\begin{align}
 \int_\Omega |F|^2e^{-q\varphi\circ\iota}
 &\le\frac{i^{n^2}}{2^n}
 \int_{\widehat\Omega}s\wedge\overline s\,e^{-q\varphi}\notag\\
 &\le C_{\mathrm{ext}}e^{-q\varphi(x)}.
 \label{eq:global-extension}
\end{align}

H\"older's inequality gives
\begin{align}
 \int_\Omega|F|^p
 &=\int_\Omega
 \left(|F|^2e^{-q\varphi\circ\iota}\right)^{p/2}
 e^{(1-p/2)\varphi\circ\iota}\notag\\
 &\le
 \left(\int_\Omega|F|^2e^{-q\varphi\circ\iota}\right)^{p/2}
 \left(\int_\Omega e^{\varphi\circ\iota}\right)^{1-p/2}\notag\\
 &\le C_{\mathrm{ext}}^{p/2}e^{-(1-p/2)\varphi(x)}.
\end{align}
Thus $F\in A^p(\Omega)$. Since $F(z)=1$,
\[
 \log K_p(z)\ge
 \left(1-\frac p2\right)\varphi(x)
 -\frac p2\log C_{\mathrm{ext}}.
\]
Taking the supremum over all admissible $\varphi$ gives the left-hand inequality.

\end{proof}

\begin{theorem}\label{thm:uniform}
On every bounded domain $\Omega\subset\mathbb C^n$,
we have $
 \log K_0=\widehat P$,
and $\log K_p$ converges locally uniformly to $\log K_0$.
More precisely, for a nonempty compact subset $S\subset\Omega$, set
\[
 B_S=\frac{n!}{\pi^n d_S^{2n}},\qquad
 C_S=\max\{1,C_{\mathrm{ext}}B_S\}.
\]
Then, for $z\in S$ and $0<p<2$,
\begin{equation}\label{eq:1/m}
 \displaystyle
 0\le\log K_0(z)-\log K_p(z)
 \le\frac p2\log C_S.
\end{equation}
The constant depends only on $n,d_S,R$.
In particular, $\log K_0$ is continuous and plurisubharmonic.
\end{theorem}

\begin{proof}
Fix $z$ and let $p\downarrow0$ in Theorem~\ref{thm:comparison}. We obtain
$\log K_p(z)\to\widehat P(z)$.
Combining this with $K_0(z)=\lim_{p\to0}K_p(z)$ gives
$\log K_0(z)=\widehat P(z)$.
By \eqref{eq:comparison} and \eqref{eq:envelope-bounds},
\begin{align*}
 0\le\widehat P(z)-\log K_p(z)
 &\le\frac p2\bigl(\widehat P(z)+\log C_{\mathrm{ext}}\bigr)\\
 &\le\frac p2\log(C_{\mathrm{ext}}B_S)
 \le\frac p2\log C_S.
\end{align*}
This proves \eqref{eq:1/m}.
For each fixed $p>0$, the function $\log K_p$ is continuous and plurisubharmonic. Continuity follows from local Cauchy estimates and
$K_p\ge1/|\Omega|$; plurisubharmonicity follows from its representation as the supremum of a locally uniformly bounded above family of logarithms of moduli of holomorphic functions.
Hence the locally uniform limit $\log K_0$ is also continuous and plurisubharmonic.
\end{proof}

\subsection{A Ramadanov-Type Theorem}

\begin{theorem}\label{thm:bounded}
Let $\{\Omega_j\}_{j=1}^\infty$ be an increasing sequence of bounded domains in $\mathbb C^n$ satisfying
$\Omega_1\subset\Omega_2\subset\cdots$, $\bigcup_j\Omega_j=\Omega$, 
where $\Omega$ is also bounded. Let $K_0$ and $K_0^j$ denote the zero-order Bergman kernels of $\Omega$ and $\Omega_j$, respectively. Then
$
K_0^{\,j}
$
converges locally uniformly to $K_0.
$
\end{theorem}

\begin{proof}
Let $K_p^j$ denote the $p$-Bergman kernel of $\Omega_j$. By Theorem~\ref{thm:uniform}, for each compact subset $S\subset\Omega$, there exists $j_0=j_0(S,\Omega)>0$ such that, whenever $j\ge j_0$ and $z\in S$,
$$
|\log K_{p}^j(z)-\log K_0^j(z)|\le Cp
$$
and
$$
|\log K_{p}(z)-\log K_0(z)|\le Cp,
$$
for every $0<p<1$ and $z\in S$.
Here $C$ depends only on $n,d(S,\partial\Omega)$ and ${\rm diam}(\Omega)$. Therefore
\begin{eqnarray*}
|\log K_{0}^j(z)-\log K_0(z)|  & \le & |\log K_{p}^j(z)-\log K_0^j(z)|+|\log K_{p}(z)-\log K_0(z)|\\
&& + |\log K_{p}^j(z)-\log K_{p}(z)|.
\end{eqnarray*}
By the Ramadanov-type theorem for the $p$-Bergman kernel, there exists $j_p\gg j_0$ such that, for $j\ge j_p$,
$$
 |\log K_{p}^j(z)-\log K_{p}(z)|\le p,\quad \forall\,z\in S.
$$
Consequently,
$$
|\log K_{0}^j(z)-\log K_0(z)|\le (2C+1)p, \quad \forall\,z\in S.
$$
\end{proof}

\subsection{Comparison of the Envelopes $P$ and $\widehat P$}

For a bounded domain $\Omega\subset\mathbb C^n$, the definitions and the preceding results give $\widehat P=\log K_0\le P$ on $\Omega$. This leads to a natural question.

\begin{question}
{When does $\widehat P=P$ hold?}
 \end{question}

Every bounded planar domain is pseudoconvex, so Theorem~\ref{th:CK} gives $\widehat P=P$ when $n=1$. For $n\ge1$, Theorems~\ref{th:CK} and~\ref{thm:uniform} give the same equality whenever $\Omega$ is a bounded complete K\"ahler domain.
In particular, if $\Omega$ is a bounded pseudoconvex domain and $E$ is a relatively closed complete pluripolar subset of $\Omega$, then $\widehat P=P$ still holds for the domain $\Omega\setminus E$. The following result shows that ``complete pluripolar'' can be weakened to ``pluripolar''.

\begin{theorem}\label{th:pluripolar}
Let $\Omega\subset\mathbb C^n$ be a bounded pseudoconvex domain, $n\ge2$, let $E\subset\Omega$ be relatively closed and pluripolar, and set $D=\Omega\setminus E$. Then every $u\in\operatorname{PSH}(D)$ has an extension $\widehat u\in\operatorname{PSH}(\widehat D)$ satisfying
\begin{equation}\label{eq:polar-extension}
\widehat u\circ\iota=u.
\end{equation}
Consequently, on $D$ we have
\begin{equation}\label{eq:polar-envelope}
\widehat P_D=P_D.
\end{equation}
\end{theorem}

The proof of this theorem will be given in \S\,\ref{sec:pluripolar}. The next proposition shows that the converse of Theorem~\ref{th:pluripolar} is false.

\begin{proposition}\label{prop:converse-pluripolar}
For every $n\ge2$, there exist a bounded pseudoconvex domain $\Omega\subset\mathbb C^n$ and a relatively closed set $E\subset\Omega$ of measure zero such that $E$ is not pluripolar, $D=\Omega\setminus E$ is a domain, and the following hold:
\begin{enumerate}[(i)]
\item The envelope of holomorphy of $D$ can be realized as a domain in $\mathbb C^n$, and
\[
D\subsetneq\widehat D\subsetneq\Omega;
\]
\item Every $u\in\operatorname{PSH}(D)$ has an extension $\widehat u\in\operatorname{PSH}(\widehat D)$ satisfying $\widehat u|_D=u$;
\item $\widehat P_D=P_D$ on $D$.
\end{enumerate}
\end{proposition}

In Proposition~\ref{prop:converse-pluripolar}, every plurisubharmonic function still extends to the envelope of holomorphy. We next show that the equality $P_D=\widehat P_D$ alone does not imply this extension property.

\begin{proposition}\label{prop:equal-envelopes-no-extension}
For every $n\ge2$, there exists a bounded domain $D\subset\mathbb C^n$ whose envelope of holomorphy is
$\widehat D=\Delta^n$ and such that
\begin{equation}\label{eq:equal-env-explicit}
P_D(z)=\widehat P_D(z)
=-n\log\pi-2\sum_{j=1}^{n}\log(1-|z_j|^2),
\qquad z\in D.
\end{equation}
However, there exists a bounded continuous function $u\in\operatorname{PSH}(D)$
which does not extend to a plurisubharmonic function on $\widehat D$.
\end{proposition}

On the other hand, we have

 \begin{proposition}\label{prop:PvsPhat}
 There exist a bounded pseudoconvex domain ${\Omega}\subset \mathbb C^n$ ($n\ge 2$) and a closed subset $E$ of measure zero such that, for the domain ${\Omega}\setminus E$,
 $
 \widehat{P}<P
 $
 at certain points sufficiently close to $E$.
 \end{proposition}
 
{The proofs of Proposition~\ref{prop:converse-pluripolar}, Proposition~\ref{prop:equal-envelopes-no-extension} and Proposition~\ref{prop:PvsPhat} will be given in Appendix.}

\subsection{Strict Plurisubharmonicity}

For an upper semicontinuous function $u$ on a domain $\Omega$, define its generalized Levi form by
$$
i\partial \bar{\partial}{u}(z;X)
:=
\liminf_{r\to0^{+}}
\frac{1}{r^{2}}
\left\{
\frac{1}{2\pi}
\int_{0}^{2\pi}
u\bigl(z+re^{i\theta}X\bigr)\,d\theta-u(z)
\right\}.
$$
Recall the definition of the Carath\'eodory metric:
$$
 C(z;X)=C_\Omega(z;X):=\sup\left\{|Xf(z)|:f\in A^\infty(\Omega), f(z)=0, \|f\|_\infty=1\right\}.
 $$
By \cite{ChenZhang2022}, we have $i\partial\bar\partial\log K_p(z;X)\ge C(z;X)^2$ for every $p>0$. A standard limiting argument gives the following result.
 
 \begin{theorem}
Let $\Omega$ be a bounded domain. Then
 \begin{equation}\label{eq:ddbar}
 i\partial\bar{\partial} \log K_0(z;X)\ge C(z;X)^2.
 \end{equation}
In particular, $\widehat P=\log K_0$ is continuous and strictly plurisubharmonic.
\end{theorem}  

\begin{proof}
Fix $z_0\in\Omega$ and $X\in\mathbb C^n$. We may assume that $X\ne0$.
Set
$$
u_{p}(z)=\log K_{p}(z),
\quad
u(z)=\log K_{0}(z).
$$
Choose $r>0$ such that
$z_0 +\zeta X\in\Omega,
\ |\zeta|<r.$
On the disc
$\mathbb{D}_{r}
=
\{\zeta\in\mathbb{C}:|\zeta|<r \}$
define
$$
\kappa_p (\zeta)
=
u_p (z_{0}+\zeta X),
\quad
\kappa (\zeta)
=
u(z_{0}+\zeta X),\quad h(\zeta)
=
C_{\Omega}(z_{0}+\zeta X;X)^{2}.
$$
The inequality $i\partial\bar\partial\log K_p(z;X)\ge C(z;X)^2$ means that
$
\Box\, \kappa_p \geq h
$
in the sense of distributions on $\mathbb D_r$; that is,
$$
\int_{\mathbb{D}_{r}}
\kappa_p \Box{\phi}
\geq
\int_{\mathbb{D}_{r}}
h{\phi}
$$
for every nonnegative test function $\phi\in C_0^\infty(\mathbb D_r)$.
Here $\Box=\frac{\partial^2}{\partial\zeta\partial\bar\zeta}$ denotes the complex Laplacian.

On the other hand,
$\kappa_p \to \kappa$
locally uniformly on $\mathbb D_r$, and hence
$$
\int_{\mathbb{D}_{r}}
\kappa \Delta{\phi}
\geq 4
\int_{\mathbb{D}_{r}}
h{\phi}.
$$
Thus
$
\Delta \kappa = 4 \Box \kappa \geq 4h
$
in the sense of distributions.

The infinitesimal Carath\'eodory metric of a bounded domain is continuous, so $h$ is continuous on
$\mathbb D_r$. By the Green--Jensen formula,
for all sufficiently small $r>0$, we have
$$
\frac{1}{2\pi}
\int_{0}^{2\pi}
\kappa\bigl(re^{i\theta}\bigr)\,d\theta
-\kappa(0)
\geq
\frac{1}{2\pi}
\int_{|\zeta|<r}
\log\frac{r}{|\zeta|}
\,4h(\zeta)\,dA(\zeta).
$$
Since
$h(\zeta)=h(0)+o(1),$
and
$$
\int_{|\zeta|<r}
\log\frac{r}{|\zeta|}\,dA(\zeta)
=
\frac{\pi r^{2}}{2},
$$
we obtain
$$
\frac{1}{2\pi}
\int_{0}^{2\pi}
\kappa \bigl(re^{i\theta}\bigr)\,d\theta
-\kappa(0)
\geq
r^{2}h(0)+o(r^{2}).
$$
Dividing by $r^2$ and letting $r\to0^+$ gives \eqref{eq:ddbar}.
\end{proof}

\section{Zero-Order Extremal Potentials}

Throughout this section, let $\Omega\subset\mathbb C^n$ be an arbitrary bounded domain, with envelope of holomorphy $(\widehat\Omega,\varpi,\iota)$ as in Section 3. We use the class
$$
 \mathcal P_{\mathrm{ext}}(\Omega)
 :=\{u\circ\iota:u\in\operatorname{PSH}(\widehat\Omega)\}
 \subset\operatorname{PSH}(\Omega).
$$
All potentials and measures below are defined on $\Omega$, and all exponential integrals are taken over $\Omega$. Thus the envelope in \eqref{eq:envelope} is
\[
 \widehat P(z)=\sup\left\{\varphi(z):
 \varphi\in\mathcal P_{\mathrm{ext}}(\Omega),\
 \int_\Omega e^\varphi\,dV\le1\right\}
 =\log K_0(z),
\]
where the last equality follows from Theorem~\ref{thm:uniform}. The class $\mathcal P_{\mathrm{ext}}(\Omega)$ is closed under addition, multiplication by positive constants, and addition of constants. If $\Omega$ is pseudoconvex, then $\widehat\Omega=\Omega$ and $\mathcal P_{\mathrm{ext}}(\Omega)=\operatorname{PSH}(\Omega)$. Theorem~\ref{th:pluripolar} further shows that these two classes coincide when $\Omega$ is the complement of a relatively closed pluripolar set in a bounded pseudoconvex domain. On a general bounded domain, the two classes must still be distinguished. In what follows, uniqueness of an extremal potential always means uniqueness of its restriction to $\Omega$; no uniqueness is asserted for its extension to $\widehat\Omega$.

\subsection{An Unconstrained Maximization Formula}

The class $\mathcal P_{\mathrm{ext}}(\Omega)$ is invariant under addition of constants. After normalization, \eqref{eq:envelope} can therefore be written as a maximization problem for a functional without an explicit integral constraint.

\begin{proposition}\label{prop:unconstrained}
For every $z\in\Omega$,
\begin{equation}\label{eq:unconstrained}
  \widehat P(z)
  =
  \sup_{\substack{\varphi\in\mathcal P_{\mathrm{ext}}(\Omega)\\
  0<\int_\Omega e^\varphi<\infty}}
  \left\{
    \varphi(z)
    -\log\int_\Omega e^\varphi
  \right\}.
\end{equation}
\end{proposition}

\begin{proof}
Given $\varphi\in\mathcal P_{\mathrm{ext}}(\Omega)$ with $0<\int_\Omega e^\varphi<\infty$, set
\[
  \widetilde\varphi
  :=
  \varphi-
  \log\int_\Omega e^\varphi.
\]
Then
$
  \int_\Omega e^{\widetilde\varphi}=1,
$
and
\[
  \widetilde\varphi(z)
  =
  \varphi(z)-
  \log\int_\Omega e^\varphi.
\]
Thus the right-hand side of \eqref{eq:unconstrained} is at most $\widehat P(z)$. Conversely, every admissible function in \eqref{eq:envelope} with positive exponential integral can be normalized in this way, giving the reverse inequality. The admissible function identically equal to $-\infty$ does not affect the supremum.
\end{proof}

\subsection{An Equivalent Minimization Problem for Exponential Integrals}

\begin{proposition}\label{thm:I0}
Define
\begin{equation}\label{eq:I0def}
  I_0(z)
  :=
  \inf_{\substack{\psi\in \mathcal P_{\mathrm{ext}}(\Omega)\\ \psi(z)=0}}
  \int_\Omega e^\psi.
\end{equation}
Then
\begin{equation}\label{eq:K0I0}
  \widehat P(z)=-\log I_0(z),
  \qquad
  K_0(z)=\frac1{I_0(z)}.
\end{equation}
\end{proposition}

\begin{proof}
For every admissible function $\varphi$ in \eqref{eq:unconstrained} with $\varphi(z)>-\infty$, set
\[
  \psi:=\varphi-\varphi(z).
\]
Then $\psi\in\mathcal P_{\mathrm{ext}}(\Omega)$, $\psi(z)=0$, and
\[
  \varphi(z)-\log\int_\Omega e^\varphi
  =
  -\log\int_\Omega e^\psi.
\]
Conversely, every $\psi\in\mathcal P_{\mathrm{ext}}(\Omega)$ with $\psi(z)=0$ can be substituted directly. Taking the supremum over all admissible functions gives
\[
  \widehat P(z)
  =
  \sup_{\psi(z)=0}
  \left[-\log\int_\Omega e^\psi\right]
  =
  -\log I_0(z).
\]
Exponentiating gives the second identity.
\end{proof}

\begin{corollary}\label{cor:bestconstant}
The number $K_0(z)$ is the sharp constant for which the following inequality holds for every $\varphi\in\mathcal P_{\mathrm{ext}}(\Omega)$:
\begin{equation}\label{eq:bestconstant}
  e^{\varphi(z)}
  \le
  K_0(z)\int_\Omega e^\varphi.
\end{equation}
If the integral on the right-hand side is $+\infty$, the inequality is understood to hold trivially.
\end{corollary}

\begin{proof}
If $\varphi\equiv-\infty$, the inequality is immediate. Otherwise, when the integral is finite, \eqref{eq:unconstrained} gives
\[
  \varphi(z)-\log\int_\Omega e^\varphi
  \le \widehat P(z)=\log K_0(z).
\]
Exponentiating yields \eqref{eq:bestconstant}. Sharpness follows from the definition of the supremum: if $K_0(z)$ is replaced by any strictly smaller constant, the inequality fails for a suitable nearly extremal admissible function.
\end{proof}

\subsection{Existence and Uniqueness of Extremal Potentials}\label{sec:extremal}

For a fixed evaluation point $z$, a basic question is whether the supremum defining $\widehat P(z)$ is attained by a function in $\mathcal P_{\mathrm{ext}}(\Omega)$. We show that such a function exists and is unique after integral normalization.

\begin{theorem}\label{thm:extremal}
Fix $z\in\Omega$. There exists a unique function
$
  \varphi_z\in \mathcal P_{\mathrm{ext}}(\Omega)
$
satisfying
\begin{equation}\label{eq:extremalconditions}
  \int_\Omega e^{\varphi_z}=1,
  \qquad
  \varphi_z(z)=\widehat P(z).
\end{equation}
Equivalently, if
\begin{equation}\label{eq:etaz}
  \eta_z:=\varphi_z-\widehat P(z),
\end{equation}
then $\eta_z$ is the unique minimizer in \eqref{eq:I0def}, and it satisfies
\begin{equation}\label{eq:etaextremal}
  \eta_z(z)=0,
  \qquad
  \int_\Omega e^{\eta_z}
  =I_0(z)=\frac1{K_0(z)}.
\end{equation}
\end{theorem}

The proof uses the following form of Hartogs' lemma.

\begin{lemma}\label{lm:Hartogs}
Let $D\subset\mathbb C^n$ be a domain, and suppose that $\varphi_j,\varphi\in{\rm PSH}(D)$ satisfy
$$
\varphi_j\longrightarrow \varphi\quad \text{in } L^1_{\rm loc}(D).
$$
If $z_j\to z\in D$, then
$$
\limsup_{j\to \infty} \varphi_j(z_j)\le \varphi(z).
$$
\end{lemma}

\begin{proof}
We include the proof for completeness.
Choose $r>0$ such that $B(z,2r)\subset\subset D$. For all sufficiently large $j$,
$$
\varphi_j(z_j)\le \frac1{|B(z_j,r)|}\int_{B(z_j,r)} \varphi_j = \frac1{|B(z,r)|}\int_{B(z_j,r)} \varphi_j.
$$
Moreover,
$$
\left|\int_{B(z_j,r)} (\varphi_j-\varphi)\right|\le \|\varphi_j-\varphi\|_{L^1(B(z,2r))}\to 0,
$$
and the local integrability of $\varphi$ gives
$$
\int_{B(z_j,r)} \varphi\to \int_{B(z,r)} \varphi.
$$
Hence
$$
\limsup_{j\to \infty} \varphi_j(z_j) \le \frac{1}{|B(z,r)|}\int_{B(z,r)} \varphi.
$$
As $r\downarrow0$, the right-hand side tends to $\varphi(z)$.
\end{proof}

\begin{lemma}\label{lem:extendible-compactness}
The family
\[
 \left\{u\in\operatorname{PSH}(\widehat\Omega):
 \int_\Omega e^{u\circ\iota}\le1\right\}
\]
is locally uniformly bounded above on $\widehat\Omega$. Consequently, for a sequence $\varphi_j\in\mathcal P_{\mathrm{ext}}(\Omega)$ satisfying $\int_\Omega e^{\varphi_j}\le1$, every $L^1_{\mathrm{loc}}(\Omega)$ cluster point belongs to $\mathcal P_{\mathrm{ext}}(\Omega)$ and has exponential integral at most $1$. Such a cluster point exists whenever no subsequence converges locally uniformly to $-\infty$ on $\Omega$.
\end{lemma}

\begin{proof}
Fix a compact set $L\subset\widehat\Omega$. The restriction map from $\mathcal O(\widehat\Omega)$ to $\mathcal O(\Omega)$ is a continuous bijection between Fr\'echet spaces. By the open mapping theorem, its inverse is continuous. Thus there are a compact set $K\subset\Omega$ and a constant $C>0$ such that
\[
 \sup_L|f|\le C\sup_{\iota(K)}|f|,
 \qquad f\in\mathcal O(\widehat\Omega).
\]
Applying this inequality to $f^m$ and letting $m\to\infty$ removes $C$. Hence $L$ is contained in the holomorphic hull of $\iota(K)$. On a Stein manifold, the holomorphic hull and the plurisubharmonic hull of a compact set coincide (see \cite{DemaillyBook}), so
\[
 \sup_Lu\le\sup_{\iota(K)}u,
 \qquad u\in\operatorname{PSH}(\widehat\Omega).
\]
For the normalized family in the statement, the submean-value inequality on balls contained in $\Omega$ gives a uniform upper bound for the right-hand side. This proves the first assertion.

Choose an extension $u_j$ of each $\varphi_j$. The compactness theorem for plurisubharmonic functions on the connected manifold $\widehat\Omega$ gives a subsequence that either converges locally uniformly to $-\infty$ or converges in $L^1_{\mathrm{loc}}(\widehat\Omega)$ to a plurisubharmonic function $u$. In the second case, the restrictions converge to $u\circ\iota$, and Fatou's lemma gives the integral bound. If a subsequence already converges in $L^1_{\mathrm{loc}}(\Omega)$, the first case is impossible, and its limit must be $u\circ\iota$. The remaining assertions follow in the same way.
\end{proof}

\begin{proof}[Proof of Theorem~\ref{thm:extremal}]
We first prove existence. Choose a sequence $\varphi_j\in\mathcal P_{\mathrm{ext}}(\Omega)$ such that
\begin{equation}\label{eq:maxseq}
  \int_\Omega e^{\varphi_j}=1,
  \qquad
  \varphi_j(z)\longrightarrow \widehat P(z).
\end{equation}
Any nearly extremal sequence can be adjusted by adding constants so that each exponential integral equals $1$.

By Lemma~\ref{lem:extendible-compactness}, the normalized extensions are locally uniformly bounded above on $\widehat\Omega$. Equation~\eqref{eq:maxseq} rules out any subsequence converging locally uniformly to $-\infty$ near $z$. Thus, after passing to a subsequence, we have
\[
 \varphi_j\longrightarrow\varphi_z
 \quad\text{in }L^1_{\mathrm{loc}}(\Omega),
 \qquad \varphi_z\in\mathcal P_{\mathrm{ext}}(\Omega).
\]

Passing to a further subsequence, we may assume convergence almost everywhere. Fatou's lemma gives
\[
  \int_\Omega e^{\varphi_z}
  \le
  \liminf_{j\to\infty}
  \int_\Omega e^{\varphi_j}
  =1.
\]
Lemma~\ref{lm:Hartogs} gives
\[
  \varphi_z(z)
  \ge
  \limsup_{j\to\infty}\varphi_j(z)
  =\widehat P(z).
\]
Since $\varphi_z$ is admissible, the definition of $\widehat P(z)$ also gives $\varphi_z(z)\le\widehat P(z)$. Therefore
\[
  \varphi_z(z)=\widehat P(z).
\]
Finally, if $c:=\int_\Omega e^{\varphi_z}<1$, then
\[
  \varphi_z-\log c
\]
is an admissible function with exponential integral $1$ whose value at $z$ is strictly greater than $\widehat P(z)$, a contradiction. Hence $c=1$.

We next prove uniqueness.
Suppose that both $\varphi_z^{(1)}$ and $\varphi_z^{(2)}$ satisfy \eqref{eq:extremalconditions}. Set
\[
  \psi:=\frac{\varphi_z^{(1)}+\varphi_z^{(2)}}2.
\]
Then $\psi\in\mathcal P_{\mathrm{ext}}(\Omega)$ and $\psi(z)=\widehat P(z)$. By the Cauchy--Schwarz inequality,
\[
  \int_\Omega e^\psi
  =
  \int_\Omega
  e^{\varphi_z^{(1)}/2}
  e^{\varphi_z^{(2)}/2}
  \le1.
\]
If this inequality were strict, adding a normalizing constant to $\psi$ would give an admissible function whose value at $z$ exceeds $\widehat P(z)$, a contradiction. Equality must therefore hold. The equality case of the Cauchy--Schwarz inequality gives
\[
  e^{\varphi_z^{(1)}/2}
  =c\,e^{\varphi_z^{(2)}/2}
\quad\text{almost everywhere},
\]
so the two plurisubharmonic functions differ by a constant. Integral normalization forces the proportionality constant $c$ to equal $1$, and hence
\[
  \varphi_z^{(1)}=\varphi_z^{(2)}.
\]
\end{proof}

To unify the notation, write
$
m_{0,z}=m_0(z,\cdot):={\eta_z},
$
and call it the zero-order minimizing potential. Similarly, we call $M_{0,z}=M_0(z,\cdot):=\varphi_z$ the zero-order maximizing potential.  {We immediately obtain}

\begin{proposition}\label{prop:basicM}
For all $z,w\in\Omega$, the following properties hold:
\begin{enumerate}
\item For fixed $z$, the function $M_{0,z}$ belongs to $\mathcal P_{\mathrm{ext}}(\Omega)$ and is therefore plurisubharmonic.
  \item
 $
    \int_\Omega e^{M_{0,z}} =1;
  $
  \item
  $
    M_{0,z}(z)=\widehat P(z)=\log K_0(z);
 $
  \item
  $
    M_{0,z}(w)\le \widehat P(w).
  $
\end{enumerate}
\end{proposition}

Define
\begin{equation}\label{eq:D0}
d_0(z,w):=\widehat P(w)-M_{0,z}(w)\in[0,+\infty].
\end{equation}
This quantity measures the gap at $w$ between the envelope and the extremal potential based at $z$.

\subsection{Submean-Value Inequalities and Reproducing Formulas}

Define the probability measure
\begin{equation}\label{eq:muz}
  \,d\mu_z(w):=e^{M_{0,z}(w)}\,d V(w).
\end{equation}

\begin{theorem}\label{thm:jensen}
For every $z\in\Omega$:
\begin{enumerate}
\item If $\varphi\in\mathcal P_{\mathrm{ext}}(\Omega)\cap L^\infty(\Omega)$, then
  \begin{equation}\label{eq:jensen}
    \varphi(z)\le\int_\Omega \varphi\,d\mu_z.
  \end{equation}
\item If $\varphi\in\mathcal P_{\mathrm{ext}}(\Omega)$, then
  \begin{equation}\label{eq:exp-jensen}
  e^{\varphi(z)}\le \int_\Omega e^{\varphi}\,d\mu_z. 
  \end{equation}
\item If $h$ is bounded on $\Omega$ and is the restriction of a pluriharmonic function on $\widehat\Omega$, then
  \begin{equation}\label{eq:plurihar-repro}
    h(z)=\int_\Omega h\,d\mu_z.
  \end{equation}
\item For every $f\in\mathcal O(\Omega)$ satisfying $\int_\Omega|f|^2\,d\mu_z<\infty$ (which holds automatically when $f$ is bounded),
  \begin{equation}\label{eq:hol-repro}
    f(z)=\int_\Omega f  \,d\mu_z.
  \end{equation}
\item In particular,
  \begin{equation}\label{eq:barycenter}
    z_j=\int_{w\in \Omega} w_j e^{M_{0,z}(w)},
    \quad j=1,\ldots,n.
  \end{equation}
\end{enumerate}
\end{theorem}

\begin{proof}
Fix a bounded function $\psi\in\mathcal P_{\mathrm{ext}}(\Omega)$. For $t\ge0$, the function $M_{0,z}+t\psi$ still belongs to $\mathcal P_{\mathrm{ext}}(\Omega)$. Since $M_{0,z}$ maximizes the functional
\[
  \mathcal J_z(\varphi)
  :=\varphi(z)-\log\int_\Omega e^\varphi,
\]
the right derivative along this variation at $t=0$ is nonpositive:
\[
  0\ge
  \left.\frac{\,d}{\,d t}\right|_{0^+}
  \mathcal J_z(  M_{0,z} +t\psi)
  =\psi(z)-\int_\Omega \psi\,d\mu_z.
\]
This proves \eqref{eq:jensen}. If $h$ has the stated pluriharmonic extension, perturbations of either sign still belong to $\mathcal P_{\mathrm{ext}}(\Omega)$. The first derivative is therefore zero, giving \eqref{eq:plurihar-repro}.

If $\varphi\equiv-\infty$ or $\int_\Omega e^\varphi\,d\mu_z=\infty$, then \eqref{eq:exp-jensen} is immediate. We may therefore assume that this integral is positive and finite. Then
$$
\widetilde{\varphi}:=M_{0,z} +\varphi -\log \int_\Omega e^{\varphi}\,d\mu_z
$$
belongs to $\mathcal P_{\mathrm{ext}}(\Omega)$ and satisfies
$
\int_\Omega e^{\widetilde{\varphi}} =1.  
$
Therefore
$$
\widehat P(z)\ge \widetilde{\varphi}(z) = \widehat P(z) + \varphi (z) -\log \int_\Omega e^{\varphi}\,d\mu_z,
$$
which proves \eqref{eq:exp-jensen}.

Let $g\in\mathcal O(\Omega)$ satisfy $g(z)=0$ and $\int_\Omega|g|^2\,d\mu_z<\infty$. The function $g$ extends holomorphically to $\widehat\Omega$, so $\log|1+tg|^2\in\mathcal P_{\mathrm{ext}}(\Omega)$. Applying \eqref{eq:exp-jensen} to this function gives
$$
1\le \int_\Omega |1+t g|^2\,d\mu_z,\quad \forall\,t\in \mathbb C.
$$
Hence
$$
\int_\Omega g\,d\mu_z=0. 
$$
Applying this to $g=f-f(z)$ gives \eqref{eq:hol-repro}; taking the coordinate functions gives \eqref{eq:barycenter}.
\end{proof}

\begin{remark}
Although $e^{M_{0,z}(w)}$ is not a holomorphic kernel, it is a positive probability density kernel with the reproducing property: integration against the associated measure reproduces every bounded holomorphic function, and its barycenter is exactly the base point $z$. Thus the map
\[
  z\longmapsto\mu_z=e^{M_{0,z}}dV
\]
embeds the domain into a space of absolutely continuous probability measures satisfying Jensen's inequality for bounded functions in $\mathcal P_{\mathrm{ext}}(\Omega)$. On a pseudoconvex domain, these measures satisfy Jensen's inequality for all bounded plurisubharmonic functions.
\end{remark}

\begin{remark}
For finite $p$, there are analogous positive reproducing measures. For any choice of a $p$-minimizer $m_{p,z}$, set
\begin{equation}\label{eq:mupz}
  \,d\mu_{p,z}(w)
  :=K_p(z)|m_{p,z}(w)|^p\,d V(w).
\end{equation}
By \cite{ChenZhang2022}, if $f\in H^\infty(\Omega)$ and $f(z)=0$, then
\[
  \int_\Omega |m_{p,z}|^p f\,d V=0.
\]
Therefore
\begin{equation}\label{eq:finite-repro}
  f(z)=\int_\Omega f(w)\,d\mu_{p,z}(w),
  \quad f\in H^\infty(\Omega).
\end{equation}
We shall prove below that $\mu_{p,z}\to\mu_z$ in total variation.
\end{remark}

\subsection{A Hellinger-Type Distance}

\begin{lemma}\label{lem:hellinger}
Let $z\in\Omega$, and let $\psi\in\mathcal P_{\mathrm{ext}}(\Omega)$ satisfy
$
  \int_\Omega e^\psi=1.
$
Then
\begin{equation}\label{eq:hellinger-stability}
  \int_\Omega
  \left[ e^{\psi/2}-e^{M_{0,z}/2}\right ]^2
  \le \widehat P(z)-\psi(z).
\end{equation}
If $\psi(z)=-\infty$, the right-hand side is interpreted as $+\infty$.
\end{lemma}

\begin{proof}
Set
\[
  A:=\int_\Omega e^{(\psi+M_{0,z})/2}.
\]
By the Cauchy--Schwarz inequality, $0<A\le1$. The function
\[
  \frac{\psi+M_{0,z}}2-\log A
\]
is normalized and admissible, so its value at $z$ is at most $\widehat P(z)$. Thus
\[
  -\log A\le\frac{\widehat P(z)-\psi(z)}2.
\]
On the other hand,
\[
\begin{aligned}
  \int_\Omega
  \left [ e^{\psi/2}-e^{M_{0,z}/2}\right ]^2
  &=2-2A
  \le2(-\log A)\\
  &\le \widehat P(z)-\psi(z).
\end{aligned}
\]
\end{proof}

Define
\begin{equation}\label{eq:dH}
  d_H(z,w)^2
  :=
  \int_\Omega
  \left [
    e^{M_{0,z}/2}-e^{M_{0,w}/2}
  \right ]^2.
\end{equation}
This is the $L^2$ distance between the square roots of two probability densities.

\begin{corollary}\label{cor:dH-D0}
We have
\begin{equation}\label{eq:dH-D0}
  d_H(z,w)^2
  \le
  \min\{d_0(z,w),d_0(w,z)\}.
\end{equation}
\end{corollary}

\begin{proof}
Apply Lemma~\ref{lem:hellinger} first with base point $w$ and $\psi=M_{0,z}$, and then with base point $z$ and $\psi=M_{0,w}$.
\end{proof}

\begin{proposition}[A strict off-diagonal estimate]\label{prop:strict}
Let $R:={\rm diam}(\Omega)$. Then
\begin{equation}\label{eq:euclideanD}
  d_H(z,w)
  \ge
  \frac{|z-w|}{2R}.
\end{equation}
In particular,
\begin{equation}\label{eq:strict}
  M_{0,z}(w)<\widehat P(w),\quad z\ne w.
\end{equation}
\end{proposition}

\begin{proof}
Write $\rho_z=e^{M_{0,z}}$ and $\rho_w=e^{M_{0,w}}$. Both are probability densities. For any $\zeta_0\in\Omega$, \eqref{eq:barycenter} and the identity $\int_\Omega(\rho_z-\rho_w)=0$ give
\[
\begin{aligned}
  |z-w|
  &=\left|
    \int_\Omega(\zeta-\zeta_0)(\rho_z-\rho_w)
  \right|\\
  &\le R\|\rho_z-\rho_w\|_{L^1}.
\end{aligned}
\]
The Cauchy--Schwarz inequality also gives
\[
  \|\rho_z-\rho_w\|_{L^1}
  \le2d_H(z,w).
\]
Thus $d_H(z,w)^2\ge|z-w|^2/(4R^2)$. Combining this with \eqref{eq:dH-D0} gives \eqref{eq:strict}.
\end{proof}

Hence $d_H(z,w)=0$ implies $z=w$.

Nonnegativity and symmetry are immediate, and \eqref{eq:dH} gives the triangle inequality. We therefore obtain:

\begin{proposition}\label{prop:d_H-dist}
The function $d_H$ is a distance on $\Omega$.
\end{proposition}

\subsection{Biholomorphic Transformation Laws}

\begin{proposition}\label{prop:biholo}
Let $F:\Omega\to\Omega'$ be a biholomorphic map between bounded domains, and let $J_F$ denote its complex Jacobian determinant. Then
\begin{equation}\label{eq:Mtransform}
  M_{0,\Omega}(z,w)
  =
  M_{0,\Omega'}(F(z),F(w))
  +\log|J_F(w)|^2.
\end{equation}
Consequently,
\begin{equation}\label{eq:pushforward}
  F_*\mu_z^\Omega=\mu_{F(z)}^{\Omega'},
\end{equation}
and
\begin{equation}\label{eq:Dtransform}
  d_{0,\Omega}(z,w)
  =d_{0,\Omega'}(F(z),F(w)).
\end{equation}
\end{proposition}

\begin{proof}
The biholomorphic map $F$ induces a biholomorphic map $\widehat F:\widehat\Omega\to\widehat{\Omega'}$ between the envelopes of holomorphy. The holomorphic extensions of $J_F$ and $1/J_F$ have product $1$, so the extension of $J_F$ is nowhere zero. Hence the function
\[
  w\longmapsto
  M_{0,\Omega'}(F(z),F(w))+\log|J_F(w)|^2
\]
belongs to $\mathcal P_{\mathrm{ext}}(\Omega)$, and a change of variables shows that its exponential integral equals $1$. At $w=z$, its value is
\[
  \widehat P_{\Omega'}(F(z))+\log|J_F(z)|^2=\widehat P_\Omega(z).
\]
The uniqueness of the extremal potential gives \eqref{eq:Mtransform}. The remaining assertions follow immediately.
\end{proof}

\begin{proposition}\label{prop:d_H-biholo}
Let $F:\Omega\to\Omega'$ be a biholomorphic map between bounded domains. For all $z,w\in\Omega$,
\begin{equation}\label{eq:dH-invariant}
d_{H,\Omega}(z,w)
=
d_{H,\Omega'}(F(z),F(w)).
\end{equation}
\end{proposition}

\begin{proof}
By \eqref{eq:Mtransform},
\[
\sqrt{\rho^\Omega_z(\zeta)}
=
\sqrt{\rho^{\Omega'}_{F(z)}(F(\zeta))}
\,|J_F(\zeta)|.
\]
Hence
\[
\begin{aligned}
d_{H,\Omega}(z,w)^2
&=
\int_\Omega
\left|
\sqrt{\rho^{\Omega'}_{F(z)}(F(\zeta))}
-
\sqrt{\rho^{\Omega'}_{F(w)}(F(\zeta))}
\right|^2
|J_F(\zeta)|^2\,dV(\zeta).
\end{aligned}
\]
Set
$
\xi=F(\zeta).
$
Then
\[
dV(\xi)=|J_F(\zeta)|^2\,dV(\zeta).
\]
Therefore
\[
\begin{aligned}
d_{H,\Omega}(z,w)^2
&=
\int_{\Omega'}
\left|
\sqrt{\rho^{\Omega'}_{F(z)}(\xi)}
-
\sqrt{\rho^{\Omega'}_{F(w)}(\xi)}
\right|^2\,dV(\xi)\\
&=
d_{H,\Omega'}(F(z),F(w))^2.
\end{aligned}
\]
Taking square roots proves the assertion.
\end{proof}

Thus every biholomorphic map is a bijective isometry between the corresponding $d_H$ metric spaces.

\begin{proposition}\label{prop:ball}
On the unit ball $\mathbb B^n$,
$$
M_{0,z}(w)=\log \frac{n!}{\pi^n} + (n+1) \log (1-|z|^2)-2(n+1)\log |1-\langle w,z\rangle|.
$$
In this case, $M_{0,z}$ is pluriharmonic.
\end{proposition}

\begin{proof}
Let $V_n=|\mathbb B^n|=\pi^n/n!$, and take any admissible function $\varphi$. Since $e^\varphi$ is nonnegative and subharmonic,
the submean-value inequality gives
\[
 e^{\varphi(0)}\le\frac{1}{V_n}
 \int_{\mathbb B}e^{\varphi}\le\frac{1}{V_n},
\]
hence $\varphi(0)\le-\log V_n$.
The constant function $\varphi_0\equiv-\log V_n$ has exponential integral $1$ and attains this upper bound. Therefore
\begin{equation}\label{eq:center}
 \widehat P(0)=-\log V_n,\qquad M_{0,0}(w)\equiv-\log V_n.
\end{equation}
Here we have used the uniqueness of the zero-order extremal potential.

Fix $z\in\mathbb B^n$, and choose a holomorphic automorphism $F$ of $\mathbb B^n$ such that $F(z)=0$. It is well known that
\begin{equation}\label{eq:ComplexJacobian}
|J_F(w)| =   \frac{ (1-|z|^2)^{\frac{n+1}2 }}
{|1-\langle w,z\rangle|^{n+1}}.
\end{equation}
Note that
\begin{eqnarray*}
M_{0,z}(w)=M_{0,0}(F(w)) +\log |J_F(w)|^2.
\end{eqnarray*}
Substituting \eqref{eq:center} and \eqref{eq:ComplexJacobian} into this identity proves the assertion.

\end{proof}

\subsection{$L^1$ Convergence as $p\to0$}

For every $p>0$ and $z\in\Omega$, choose a minimizer $m_{p,z}$. Its holomorphic extension to $\widehat\Omega$ shows that the following function belongs to $\mathcal P_{\mathrm{ext}}(\Omega)$:
\begin{equation}\label{eq:Phi}
  {\Phi}_{p,z}(w)
  :=\log K_p(z)+p\log|m_{p,z}(w)|.
\end{equation}
Then
\begin{equation}\label{eq:Phi-normal}
  {\Phi}_{p,z}\in \mathcal P_{\mathrm{ext}}(\Omega),
  \quad
  \int_\Omega e^{{\Phi}_{p,z}}=1,
  \quad
  {\Phi}_{p,z}(z)=\log K_p(z).
\end{equation}

\begin{proposition}\label{prop:mainlimit}
Let $p_j\to0^+$ and $z_j\to z$. For each $j$, choose any $p_j$-minimizer based at $z_j$. Then
\begin{equation}\label{eq:Phi-L1}
  {\Phi}_{p_j,z_j}
  \longrightarrow
  M_{0,z}
  \quad\text{in }L^1_{\mathrm{loc}}(\Omega).
\end{equation}
In particular, for fixed $z$,
\begin{equation}\label{eq:plog-limit}
  p\log|m_{p,z}|
  \longrightarrow
  m_{0,z}
  \quad\text{in }L^1_{\mathrm{loc}}(\Omega).
\end{equation}
\end{proposition}

\begin{proof}
By \eqref{eq:Phi-normal} and Lemma~\ref{lem:extendible-compactness}, the extensions of $\{\Phi_{p_j,z_j}\}$ are uniformly bounded above on compact subsets of $\widehat\Omega$. Since $\log K_{p_j}(z_j)\to\widehat P(z)$, the sequence does not converge locally uniformly to $-\infty$. Let $\Phi$ be any $L^1_{\mathrm{loc}}(\Omega)$ cluster point. Lemma~\ref{lem:extendible-compactness} gives $\Phi\in\mathcal P_{\mathrm{ext}}(\Omega)$. By Lemma~\ref{lm:Hartogs} and Fatou's lemma,
\[
  {\Phi}(z)\ge\limsup_j{\Phi}_{p_j,z_j}(z_j)=\widehat P(z),
  \qquad
  \int_\Omega e^{\Phi}\le1.
\]
Thus $\Phi$ is a normalized extremal potential based at $z$, and uniqueness gives $\Phi=M_{0,z}$. Hence the entire sequence converges. Combining this with $\log K_p(z)\to\widehat P(z)$ gives \eqref{eq:plog-limit}.
\end{proof}

\begin{theorem}\label{thm:densitylimit}
For every compact set $S\subset\Omega$, there is a constant $C_S>0$ such that, for all $z\in S$, $0<p<1$, and any choice of a $p$-minimizer $m_{p,z}$,
\begin{equation}\label{eq:H-rate}
  \int_\Omega
  \left(
    K_p(z)^{1/2}|m_{p,z}|^{p/2}
    -e^{M_{0,z}/2}
  \right)^2
  \le C_Sp,
\end{equation}
and
\begin{equation}\label{eq:L1-rate}
  \left\|
    K_p(z)|m_{p,z}|^p-e^{M_{0,z}}
  \right\|_{L^1(\Omega)}
  \le C_S\sqrt p.
\end{equation}
Consequently,
\begin{equation}\label{eq:densitylimit}
  K_p(z)|m_{p,z}|^p
  \longrightarrow
  e^{M_{0,z}}
  \quad\text{in }L^1(\Omega).
\end{equation}
Moreover,
\begin{equation}\label{eq:modulus-limit}
  |m_{p,z}|^p
  \longrightarrow
  e^{m_{0,z}}
  \quad\text{in }L^1(\Omega),
\end{equation}
also with convergence rate $O(\sqrt p)$, uniformly for $z\in S$.
\end{theorem}

\begin{proof}
Take $\psi=\Phi_{p,z}$ in Lemma~\ref{lem:hellinger}. By \eqref{eq:Phi-normal},
\[
  \int_\Omega
  \left(e^{\Phi_{p,z}/2}-e^{M_{0,z}/2}\right)^2
  \le \widehat P(z)-\log K_p(z).
\]
Combining this with \eqref{eq:1/m} gives \eqref{eq:H-rate}. For any two probability densities $\rho$ and $\sigma$,
\[
  \|\rho-\sigma\|_{L^1}
  \le2\|\sqrt\rho-\sqrt\sigma\|_{L^2},
\]
which gives \eqref{eq:L1-rate}. Finally, $K_p\to K_0=e^{\widehat P}$ uniformly on $S$, and both $K_p$ and $K_0$ have a uniform positive lower bound on $S$. Dividing by $K_p(z)$ gives \eqref{eq:modulus-limit} and the same convergence rate.
\end{proof}

\begin{remark}
When $0<p<1$, the minimizer need not be unique. Nevertheless, for arbitrary choices of minimizers, the normalized densities
\[
  K_p(z)|m_{p,z}|^p
\]
all converge to the same probability density $e^{M_{0,z}}$. Thus, although a minimizer for finite $p$ may depend on the choice, the zero-order limit of its normalized density is unique.
\end{remark}

The $L^1_{\mathrm{loc}}$ convergence in \eqref{eq:plog-limit} allows us to apply $dd^c$. With the following normalization of the Poincar\'e--Lelong formula,
\[
  dd^c\log|f|=[Z_f],
\]
we obtain the following conclusion.

\begin{corollary}[Limit of the rescaled currents of zeros]\label{cor:zerocurrent}
For fixed $z\in\Omega$ and any choice of a $p$-minimizer $m_{p,z}$,
\begin{equation}\label{eq:zerocurrent}
  p[Z_{m_{p,z}}]
  \longrightarrow
  dd^c_w M_0(z,w)
\end{equation}
in the sense of positive closed $(1,1)$-currents.
\end{corollary}

\begin{proof}
By \eqref{eq:plog-limit},
\[
  p\log|m_{p,z}|\to M_0(z,\cdot)-\widehat P(z)
  \quad\text{in }L^1_{\mathrm{loc}}(\Omega).
\]
The operator $dd^c$ is continuous in the sense of distributions, and $\widehat P(z)$ is constant with respect to $w$. Thus
\[
  p dd^c\log|m_{p,z}|	\to dd^c_wM_0(z,w).
\]
The Poincar\'e--Lelong formula completes the proof.
\end{proof}

\subsection{Completeness of the Hellinger-Type Distance}

\begin{lemma}\label{lem:H-TV}
For all $z,w\in\Omega$,
\begin{equation}\label{eq:H-TV}
d_H(z,w)^2
\le
\|\rho_z-\rho_w\|_{L^1(\Omega)}
\le
2d_H(z,w).
\end{equation}
\end{lemma}

\begin{proof}
The inequality
\[
(\sqrt a-\sqrt b)^2\le |a-b|,
\qquad a,b\ge0,
\]
gives
\[
d_H(z,w)^2
=
\int_\Omega(\sqrt{\rho_z}-\sqrt{\rho_w})^2
\le
\|\rho_z-\rho_w\|_{L^1}.
\]
On the other hand, since
\[
|\rho_z-\rho_w|
=
|\sqrt{\rho_z}-\sqrt{\rho_w}|(\sqrt{\rho_z}+\sqrt{\rho_w}),
\]
the Cauchy--Schwarz inequality gives
\[
\begin{aligned}
\|\rho_z-\rho_w\|_{L^1}
&\le
d_H(z,w)
\bigl(\|\sqrt{\rho_z}\|_2+\|\sqrt{\rho_w}\|_2\bigr)\\
&=
2d_H(z,w).
\end{aligned}
\]
\end{proof}

\begin{proposition}\label{prop:topology}
For a sequence $\{z_j\}\subset\Omega$ and a point $z\in\Omega$,
\[
z_j\to z\quad\text{in the Euclidean topology}
\]
if and only if
\[
d_H(z_j,z)\to0.
\]
Thus $d_H$ induces the usual topology on $\Omega$.
\end{proposition}

\begin{proof}
Write
\[
 \varphi_j=M_{0,z_j},\qquad \varphi_z=M_{0,z},
 \qquad \rho_{z_j}=e^{\varphi_j},\quad \rho_z=e^{\varphi_z}.
\]

If $d_H(z_j,z)\to0$, then Proposition~\ref{prop:strict} gives
\[
 |z_j-z|\le 2\operatorname{diam}(\Omega)\,d_H(z_j,z)
 \to 0.
\]

Conversely, suppose that $z_j\to z$. We first show that
\begin{equation}\label{eq:density-continuity}
 \rho_{z_j}\longrightarrow\rho_z
 \qquad\text{in }L^1(\Omega).
\end{equation}
The continuity of $\widehat P=\log K_0$, Lemmas~\ref{lm:Hartogs} and~\ref{lem:extendible-compactness}, and Fatou's lemma imply that every $L^1_{\mathrm{loc}}$ cluster point of $\{\varphi_j\}$ is an admissible maximizer at $z$. As in the proof of Theorem~\ref{thm:extremal}, integral normalization and uniqueness show that this cluster point is $\varphi_z$. Hence $\{\varphi_j\}$ has a subsequence $\{\varphi_{j_k}\}$ such that
\[
 e^{\varphi_{j_k}}\longrightarrow e^{\varphi_z}
 \quad\text{almost everywhere on }\Omega,
 \qquad
 \int_\Omega e^{\varphi_{j_k}}
 =\int_\Omega e^{\varphi_z}=1.
\]
Scheff\'e's lemma gives
\[
 \|e^{\varphi_{j_k}}-e^{\varphi_z}\|_{L^1(\Omega)}\longrightarrow0.
\]
Every subsequence of the original sequence has a further subsequence with this $L^1$ convergence.
Therefore the entire sequence satisfies \eqref{eq:density-continuity}.
Finally, \eqref{eq:H-TV} gives $d_H(z_j,z)\to0$.
\end{proof}

\begin{theorem}\label{th:d_H-complete}
If $\Omega$ is a bounded hyperconvex domain, then $(\Omega,d_H)$ is a complete metric space.
\end{theorem}

\begin{proof}
Let $\{z_j\}\subset\Omega$ be a $d_H$-Cauchy sequence. We show that it converges in $\Omega$.

By \eqref{eq:euclideanD},
$
|z_j-z_k|
\le
2R\,d_H(z_j,z_k).
$
Thus $\{z_j\}$ is a Euclidean Cauchy sequence. Since $\overline\Omega$ is compact, there exists
$
z_\infty\in\overline\Omega
$
such that
$
z_j\to z_\infty.
$
It remains to show that
$
z_\infty\in\Omega.
$
Set
\[
\xi_j:=\sqrt{\rho_{z_j}}.
\]
Since
\[
\|\xi_j-\xi_k\|_{L^2}
=
d_H(z_j,z_k),
\]
the sequence $\{\xi_j\}$ is Cauchy in $L^2(\Omega)$. By the completeness of $L^2$, there exists
$
\xi\in L^2(\Omega)
$
such that
\[
\xi_j\to \xi\quad\text{in }L^2(\Omega).
\]
Since each $\xi_j\ge0$, we have $\xi\ge0$ almost everywhere.
Moreover,
\[
\|\xi\|_{L^2}
=
\lim_{j\to\infty}\|\xi_j\|_{L^2}
=1.
\]
Define
\[
\rho:=\xi^2,\qquad
d\mu:=\rho\,dV.
\]
Then
$\mu$ is an absolutely continuous probability measure on $\Omega$.
Note that
\[
\begin{aligned}
\|\rho_{z_j}-\rho\|_{L^1}
&=
\|\xi_j^2-\xi^2\|_{L^1}\\
&\le
\|\xi_j-\xi\|_{L^2}
\|\xi_j+\xi\|_{L^2}\\
&\le
2\|\xi_j-\xi\|_{L^2}
\to0.
\end{aligned}
\]
Hence
\begin{equation}\label{eq:L1-limit-density}
\rho_{z_j}\to\rho
\quad\text{in }L^1(\Omega).
\end{equation}
In particular, for every $f\in L^\infty(\Omega)$,
\begin{equation}\label{eq:test-limit}
\int_\Omega f\,d\mu_{z_j}
\to
\int_\Omega f\,d\mu.
\end{equation}

Suppose, to the contrary, that
$
z_\infty\in\partial\Omega.
$
We derive a contradiction.
By the hyperconvexity of $\Omega$, there exists a continuous plurisubharmonic function $-1\le\psi<0$ such that
 $\psi(z)\to 0-$ $(z\to \partial \Omega)$.  
A hyperconvex domain is pseudoconvex, so $\mathcal P_{\mathrm{ext}}(\Omega)=\operatorname{PSH}(\Omega)$. Applying Jensen's inequality \eqref{eq:jensen} to $\psi$ gives
\[
\psi(z_j)
\le
\int_\Omega \psi\,d\mu_{z_j}
\le0.
\]
Therefore
\[
\int_\Omega \psi\,d\mu_{z_j}\to0.
\]
By \eqref{eq:test-limit},
\[
\int_\Omega \psi\,d\mu=0.
\]

This is impossible. Indeed, since $\psi<0$ on $\Omega$, set
\[
E_m
:=
\left\{
\zeta\in\Omega:
-\psi(\zeta)\ge\frac1m
\right\}.
\]
Then
\[
\Omega=\bigcup_{m=1}^\infty E_m.
\]
Since $\mu(\Omega)=1$, there exists $m$ such that
$
\mu(E_m)>0.
$
Hence
\[
-\int_\Omega \psi\,d\mu
=
\int_\Omega(-\psi)\,d\mu
\ge
\frac1m\mu(E_m)>0,
\]
contradicting
$
\int_\Omega \psi\,d\mu=0.
$

Therefore
$
z_\infty\in\Omega.
$

Since
$
z_j\to z_\infty\in\Omega,
$
Proposition~\ref{prop:topology} gives
$
d_H(z_j,z_\infty)\to0.
$
Thus every $d_H$-Cauchy sequence converges in $\Omega$, and $(\Omega,d_H)$ is complete.
\end{proof}

\begin{remark}
The distance $d_H$ is bounded, since
\[
0\le d_H(z,w)\le\sqrt2.
\]
Here completeness follows from the convergence of the square roots of the densities and preservation of mass in the limit. More precisely,
\[
d_H\text{-Cauchy}
\Longrightarrow
\text{square roots converge in }L^2
\Longrightarrow
\text{no loss of total mass}.
\]
Hyperconvexity further rules out convergence of the base points to the boundary. Moreover, by the Hopf--Rinow theorem, $d_H$ cannot be the intrinsic distance induced by a Riemannian metric on $\Omega$.
\end{remark}

\section{Local $C^{1,1}$ Regularity of $K_0$}

Throughout this section, except in Proposition~\ref{r9:counter58}, let $\Omega\subset\mathbb C^n$ be a bounded pseudoconvex domain, and write $M_z:=M_{0,z}$.

  \begin{theorem}\label{thm:local-pluriharmonic}
  Let $\Omega\subset \mathbb C^n$ be a bounded pseudoconvex domain. Then, for every $z\in \Omega$, $M_{0,z}$ is pluriharmonic on a neighborhood of $z$.
  \end{theorem}

\begin{proof}
We first establish an estimate on slices. Fix $R>\operatorname{diam}\Omega$, choose a unit vector
$e\in\mathbb C^n$, and let $D$ be the connected component of $\{\zeta:z+\zeta e\in\Omega\}$ containing $0$.
Put $\phi(\zeta)=M_z(z+\zeta e)$.
We claim that there exists a constant $C_0>0$ depending only on $n,R$ such that, for every $t>0$ and
$\psi\in\operatorname{SH}(D)$ with $\psi(0)>-\infty$, we have
\begin{equation}\label{r45:slice}
 e^{\psi(0)-t\phi(0)}
 \le C_0K_0(z)\int_D e^{\psi-t\phi}.
\end{equation}
To prove this, assume that the integral $I$ on the right-hand side is finite. For each integer $k\ge2$, apply the weighted extension theorem from a point with weight
$(k-1)\psi+t\phi$ to obtain $f_k\in\mathcal O(D)$ such that
\[
 f_k(0)=1,\qquad
 \int_D|f_k|^2e^{-(k-1)\psi-t\phi}
 \le C_1e^{-(k-1)\psi(0)-t\phi(0)}.
\]
By H\"older's inequality and the weighted $L^{2/k}$ extension theorem, there exists
$F_k\in\mathcal O(\Omega)$ with $F_k(z)=1$ satisfying
\begin{align*}
 \int_\Omega |F_k|^{2/k}e^{-tM_z}
 &\le C_0\int_D|f_k|^{2/k}e^{-t\phi}\\
 &\le C_0C_1^{1/k}
 e^{-(1-1/k)\psi(0)-t\phi(0)/k}I^{1-1/k}.
\end{align*}
Here the data are taken to be zero on the other components of the slice. The $L^{2/k}$ extension is obtained by iterating weighted $L^2$ extension,
with a constant independent of $k$ and the weight; see~\cite{BerndtssonPaun2012,  PaunTakayama2018}.
On the other hand, for $F(z)=1$ and $p>0$, it follows from~\eqref{eq:bestconstant} that
\[
 1\le K_0(z)\int_\Omega |F|^{p/(1+t)}
 \le K_0(z)
 \left(\int_\Omega |F|^pe^{-tM_z}\right)^{1/(1+t)},
\]
where the second inequality follows from H\"older's inequality and $\int_\Omega e^{M_{0,z}}=1$.

Taking $F=F_k$ and $p=2/k$, combining this with the preceding estimate, and letting $k\to\infty$, we obtain
\[
 e^{-(1+t)\phi(0)}\le C_0e^{-\psi(0)}I.
\]
Since $e^{\phi(0)}=K_0(z)$, this proves~\eqref{r45:slice}.

Now fix a compact subset $S\Subset\Omega$, put $K_*:=\sup_SK_0$, and choose $r>0$ such that
\begin{equation}\label{r45:radius}
 r<\operatorname{dist}(S,\partial\Omega),\qquad
 2\pi C_0RK_*r<1.
\end{equation}
For any $z\in S$ and any slice as above, put
$\lambda=(2\pi)^{-1}\Delta\phi$ and $\Delta_r=\{|\zeta|<r\}$.
If $m:=\lambda(\Delta_r)>0$, set
\[
 \nu=\frac{\lambda|_{\Delta_r}}m,\qquad
 v(\zeta)=\int_{\Delta_r}\log\frac{|\zeta-w|}{R}\,d\nu(w).
\]
The distribution $\phi-mv$ has nonnegative Laplacian, and hence has a subharmonic representative $h$ satisfying
$\phi=h+mv$. Since $\phi(0)>-\infty$, both $h(0)$ and $v(0)$ are finite.
Moreover, $v(0)\le\log(r/R)$. Jensen's inequality and Tonelli's theorem give
\[
 \int_D e^{-v}
 \le R\int_{\Delta_r}\left(\int_{\zeta\in D} \frac{1}{|\zeta-w|}\right)d\nu(w)
 \le2\pi R^2,
\]
where we have used $D\subset B(w,R)$. Taking
$t=1/m$ and $\psi=h/m$ in~\eqref{r45:slice}, we obtain
\[
 \frac Rr\le e^{-v(0)}
 \le C_0K_0(z)\int_De^{-v}
 \le2\pi C_0K_*R^2,
\]
contrary to~\eqref{r45:radius}. Thus $\lambda(\Delta_r)=0$, so the restriction to every complex line through $z$
is harmonic on the disc of radius $r$.

Choose a uniform upper bound for $P$ on $\{\operatorname{dist}(\cdot,S)\le r\}$.
Applying Harnack's inequality on each slice and using the uniform lower bound for $M_z(z)=P(z)$, we obtain
uniform upper and lower bounds for $M_z$ on $B(z,r/2)$.
Integrating the circular mean-value identity on the slices over all unit directions gives
\[
 \frac1{|\partial B(z,s)|}\int_{\partial B(z,s)}M_z\,d\sigma=M_z(z),
 \qquad 0<s<r/2.
\]
The spherical mean formula for subharmonic functions then implies that $\Delta M_z=0$ on $B(z,r/2)$.
Since $M_z$ is plurisubharmonic, its Levi matrix is positive semidefinite and has trace zero. Hence $M_z$ is pluriharmonic on this ball.
\end{proof}

\begin{remark}
For every compact subset $S\Subset\Omega$, the preceding proof and interior estimates for harmonic functions give uniform constants $c >0$ and $C>0$ such that
\begin{equation}\label{r45:derivatives}
 \sup_{B(z,c)}
 \bigl(|M_z|+|\nabla M_z|+|D^2M_z|\bigr)\le C,
 \qquad z\in S.
\end{equation}
\end{remark}

{
If pseudoconvexity is dropped, global pluriharmonicity can fail, as the following example shows.}

\begin{proposition}\label{r9:counter58}
There exist a bounded domain $\Omega\subset\C^2$ and a point $Z_*\in\Omega$ such that
\[
 M_{0,Z_*}\notin L^\infty_{\mathrm{loc}}(\Omega).
\]
In fact, one may take $Z_*=(i/2,0)$ so that
\[
 K_{0,\Omega}(Z_*)=\frac1{2\pi},\qquad
 M_{0,Z_*}(w,\eta)=\log|w|-\log\pi,
\]
and $(0,0)\in\Omega$.
\end{proposition}

{The proof of Proposition~\ref{r9:counter58} will be given in Appendix}.

\begin{theorem}\label{thm:K0-C11}
Let $\Omega\subset\mathbb C^n$ be a bounded pseudoconvex domain. Then
\[
 \log K_0,\ K_0\in C^{1,1}_{\mathrm{loc}}(\Omega).
\]
\end{theorem}

\begin{proof}
Fix a compact neighborhood $S\Subset\Omega$, and choose the uniform constants $c,C>0$ from the preceding remark satisfying~\eqref{r45:derivatives}.
Recall that
\[
 d_0(z,w)=P(w)-M_z(w),\qquad
 d_H(z,w)^2=\int_\Omega|e^{M_z/2}-e^{M_w/2}|^2.
\]
The quantitative stability estimate~\eqref{eq:dH-D0} gives
\begin{equation}\label{r45:stability}
 d_H(z,w)^2\le\min\{d_0(z,w),d_0(w,z)\}.
\end{equation}
Take $z,w\in S$ with $|z-w|<c/4$, and put $\delta=M_z-M_w$.
The two extremal potentials are harmonic and uniformly bounded on the common ball $B(z,c/2)$. Hence
\[
 \|\delta\|_{L^2(B(z,c/2))}\le Cd_H(z,w),\qquad
 \sup_{B(z,c/4)}|\nabla\delta|\le Cd_H(z,w).
\]
Together with~\eqref{r45:stability}, this gives
\begin{align*}
 2d_H(z,w)^2
 &\le d_0(z,w)+d_0(w,z)
 =\delta(z)-\delta(w)\\
 &\le C|z-w|d_H(z,w).
\end{align*}
Therefore
\begin{equation}\label{r45:quadratic}
 d_H(z,w)\le C|z-w|,\qquad
 0\le d_0(z,w)\le C|z-w|^2.
\end{equation}
By~\eqref{r45:derivatives},~\eqref{r45:quadratic}, and Taylor's formula,
\[
 P(w)=M_z(w)+d_0(z,w)
 =P(z)+\nabla M_z(z)\cdot(w-z)+O(|z-w|^2).
\]
Thus $P$ is differentiable and $\nabla P(z)=\nabla M_z(z)$. The preceding gradient estimate further yields
\begin{align*}
 |\nabla P(w)-\nabla P(z)|
 &\le|\nabla M_w(w)-\nabla M_z(w)|
      +|\nabla M_z(w)-\nabla M_z(z)|\\
 &\le Cd_H(z,w)+C|z-w|
 \le C|z-w|.
\end{align*}
Since $S$ is arbitrary, $P=\log K_0\in C^{1,1}_{\mathrm{loc}}(\Omega)$.
The identity $K_0=e^P$ then gives $K_0\in C^{1,1}_{\mathrm{loc}}(\Omega)$.
\end{proof}

\section{The Limit of the $p$-Bergman Metric as $p\to0$}

\subsection{Representation by Minimal Integrals}

Put
\begin{align}
 I_p(z)&=\inf_{\substack{f\in A^p(\Omega)\\f(z)=1}}
             \int_\Omega |f|^p=m_p(z)^p=K_p(z)^{-1},\label{eq:value-minimum}\\
 J_p(z;X)&=\inf_{\substack{f\in A^p(\Omega)\\f(z)=0,\ Xf(z)=1}}\label{eq:J_p-minimal}
             \int_\Omega |f|^p,\qquad X\ne0.
\end{align}
Rescaling the test functions gives
\begin{equation}\label{eq:ratio}
 B_p(z;X)^p=\frac{I_p(z)}{J_p(z;X)},\qquad
 \log B_p(z;X)=\frac{\log I_p(z)-\log J_p(z;X)}p.
\end{equation}
This representation shows that a finite limit of $B_p$ is determined by the \emph{first-order asymptotic behavior} of the difference between the logarithms of two extremal integrals. Thus the zero-order limit of $K_p$ alone does not determine the limit of $B_p$.

\subsection{The Planar Case}
Throughout this subsection, let $\Omega\subset\mathbb C$ be a bounded domain and fix $z\in\Omega$.
Put
\begin{equation}\label{eq:J_p-minimal2}
 J_p(z)=\inf_{\substack{f\in A^p(\Omega)\\f(z)=0,\ f'(z)=1}}
 \int_\Omega|f|^p.
\end{equation}
Every admissible function $f$ has a global factorization
$f(w)=(w-z)g(w)$, where $g\in\mathcal O(\Omega)$ and $g(z)=1$.

\begin{lemma}\label{lem:division}
Let $0<r<\operatorname{dist}(z,\partial\Omega)$. Then
\begin{equation}\label{eq:division}
 \int_\Omega|g|^p
 \le\left(1+\frac p2\right)r^{-p}
 \int_{w\in \Omega} |w-z|^p|g(w)|^p.
\end{equation}
\end{lemma}
\begin{proof}
Put
\[
 A(s)=\frac1{2\pi}\int_0^{2\pi}|g(z+se^{i\theta})|^p\,d\theta.
\]
By subharmonicity, $A(s)$ is nondecreasing in $s$.
Applying the integral form of Chebyshev's inequality to the two nondecreasing functions $A(s)$ and $s^p$
with respect to the probability measure $2s\,ds/r^2$, we obtain
\[
 \int_0^r A(s)s^{p+1}\,ds
 \ge\frac{2r^p}{p+2}\int_0^r A(s)s\,ds.
\]
This proves~\eqref{eq:division} with $\Omega$ replaced by the disc $\{w:|w-z|<r\}$.
Outside the disc, the inequality follows from $|w-z|^{-p}\le r^{-p}$.
Combining the estimates on the two regions proves the lemma.
\end{proof}

A standard normal-family argument gives an extremal function for~\eqref{eq:J_p-minimal2}. Choose one and write it as
$f_p(w)=(w-z)g_p(w)$, where $g_p(z)=1$. Then
\[
 J_p(z)=\int_{w\in \Omega} |w-z|^p|g_p(w)|^p.
\]
Put
\[
 G_p=\int_\Omega|g_p|^p,\qquad
 R=\sup_{w\in\Omega}|w-z|.
\]
By~\eqref{eq:division}, $G_p$ is finite. Moreover,
$(w-z)m_{p,z}(w)$ is a test function for~\eqref{eq:J_p-minimal2}, so
\[
 I_p(z)\le G_p\le\left(1+\frac p2\right)r^{-p}J_p(z)
 \le\left(1+\frac p2\right)\left(\frac Rr\right)^p I_p(z).
\]
That is,
\begin{equation}\label{eq:near-extremizer}
 0\le\log\frac{G_p}{I_p(z)}
 \le\log\left(1+\frac p2\right)+p\log\frac Rr=O(p).
\end{equation}
Thus, after the prescribed simple zero is factored out, $g_p$ is a near-extremal function for~\eqref{eq:value-minimum}.

Define two families of probability densities:
\begin{equation}\label{eq:two-densities}
 \rho_{p,z}=\frac{|m_{p,z}|^p}{I_p(z)},\qquad
 \tau_{p,z}=\frac{|g_p|^p}{G_p}.
\end{equation}
Both logarithms are plurisubharmonic. Put $\rho_z=e^{M_{0,z}}$. For every $S\subset\subset\Omega$,
choose $r<\operatorname{dist}(S,\partial\Omega)$ uniformly and choose a uniform upper bound for $R$. Then
\begin{eqnarray*}
\int_{\Omega} \left(\sqrt{\rho_{p,z}}-\sqrt{\rho_z}\right)^2
&\le  & \log K_0(z)-\log K_p(z) \quad (\text{by }\eqref{eq:hellinger-stability})\\
& \le & C_S p \quad (\text{by }\eqref{eq:1/m}).
\end{eqnarray*}
Moreover,
\begin{eqnarray*}
\int_\Omega \left(\sqrt{\tau_{p,z}}-\sqrt{\rho_z}\right)^2 & \le & P(z) + \log G_p\\
& = & P(z)-\log K_p(z) +\log \frac{G_p}{I_p}\le C_S p.
\end{eqnarray*}
Combining these estimates gives
\begin{equation}\label{eq:density-rate}
 \sup_{z\in S}\left(
 \|\sqrt{\rho_{p,z}}-\sqrt{\rho_z}\|_{L^2}^2
 +\|\sqrt{\tau_{p,z}}-\sqrt{\rho_z}\|_{L^2}^2\right)
 \le C_S p.
\end{equation}
This estimate does not require uniqueness of the extremal functions.

\begin{theorem}\label{thm:planar}
Let $\Omega\subset\mathbb C$ be an arbitrary bounded domain. Define
\begin{equation}\label{eq:planar-limit}
 B_0(z;X)={B_{0,\Omega}(z;X)
:=|X|\exp\left(-\int_\Omega\log|w-z|\,d\mu_z(w)\right).}
\end{equation}
Then $B_0(z;X)$ is finite and strictly positive for $X\ne0$, and
\[
 B_{p}(z;X)\longrightarrow B_{0}(z;X),\qquad p\downarrow0.
\]
More precisely, for every $S\subset\subset\Omega$ and all sufficiently small $p>0$,
\begin{equation}\label{eq:planar-rate}
 {\sup_{\substack{z\in S\\X\ne0}}
 \left|\log\frac{B_{p}(z;X)}{B_{0}(z;X)}\right|
 \le C_S\sqrt p.}
\end{equation}
\end{theorem}

\begin{proof}
By homogeneity in $X$, it suffices to take $X=1$. Put $L_z(w)=\log|w-z|$.
Since $\rho_z=e^{M_{0,z}}\le e^P$ is bounded on a neighborhood of $z$, and
$L_z$ is bounded outside this neighborhood, the integral
\(
 \int_\Omega |L_z|\rho_z
\)
is finite.
Thus~\eqref{eq:planar-limit} is well defined.

The test function $(w-z)m_{p,z}$ gives
\[
 J_p(z)\le I_p(z)\int_\Omega e^{pL_z}\rho_{p,z}.
\]
On the other hand, since $G_p\ge I_p(z)$,
\[
 J_p(z)=G_p\int_\Omega e^{pL_z}\tau_{p,z}
 \ge I_p(z)\int_\Omega e^{pL_z}\tau_{p,z}.
\]
Hence~\eqref{eq:ratio} gives
\begin{equation}\label{eq:sandwich}
 -\frac1p\log\int_\Omega e^{pL_z}\rho_{p,z}
 \le\log B_p(z;1)
 \le-\frac1p\log\int_\Omega e^{pL_z}\tau_{p,z}.
\end{equation}

Note that
\[
 \int_\Omega L_z^2\nu_{p,z}\le C_S,
 \qquad \nu_{p,z}\in\{\rho_{p,z},\tau_{p,z}\}.
\]
Indeed, these densities are uniformly bounded near the base point. The integral
$\int_{\{w:|w-z|<r\}}|\log|w-z||^2$ is finite, and $L_z$ is bounded on the complement.

For $x\le0$, we have $|e^x-1-x|\le x^2/2$.
Therefore
\[
 \int_{\Omega\cap \{w:|w-z|<1\}} e^{pL_z}\nu_{p,z}
 = \int_{\Omega\cap \{w:|w-z|<1\}} \nu_{p,z} +p\int_{\Omega\cap \{w:|w-z|<1\}} L_z\nu_{p,z}+O_S(p^2).
\]
On the other hand, for $0\le x\le c$ we have $e^x=1+x+O_c(x^2)$, so
\[
 \int_{\Omega\cap \{w:|w-z|\ge 1\}} e^{pL_z}\nu_{p,z}
 =  \int_{\Omega\cap \{w:|w-z|\ge 1\}} \nu_{p,z} +p\int_{\Omega\cap \{w:|w-z|\ge 1\}} L_z\nu_{p,z}+O_S(p^2),
\]
where we have used the uniform upper bound for $L_z$ on this region. Combining the two estimates gives
\[
 \int_\Omega e^{pL_z}\nu_{p,z}
 =1+p\int_\Omega L_z\nu_{p,z}+O_S(p^2),
\]
and hence
$$
 \frac1p\log\int_\Omega e^{pL_z}\nu_{p,z}
 =\int_\Omega L_z\nu_{p,z}+O_S(p).
$$

By the Cauchy--Schwarz inequality,
\begin{eqnarray*}
\left| \int_\Omega L_z(\nu_{p,z}-\rho_z) \right| & \le & \|\sqrt{\nu_{p,z}}-\sqrt{\rho_z}\|_{L^2} \|L_z(\sqrt{\nu_{p,z}}+\sqrt{\rho_z})\|_{L^2} \\
& \le  &  \|\sqrt{\nu_{p,z}}-\sqrt{\rho_z}\|_{L^2} \left(2\int_\Omega L_z^2(\nu_{p,z}+\rho_z)\right)^{1/2}\\
& \le &  C_S \sqrt{p}\quad (\text{by }\eqref{eq:density-rate}).
\end{eqnarray*}

Substituting into~\eqref{eq:sandwich}, we obtain
\[
 \left|\log B_p(z;1)+\int_\Omega L_z\rho_z\right|
 \le C_S\sqrt p.
\]
This proves the limit formula and the error estimate.
\end{proof}

Let $g_\Omega(w,z)$ denote the negative Green function of $\Omega$, and define
$$
\mathcal H_z(w): = g_\Omega(w,z)-\log |w-z|.
$$ 
Then $\mathcal H_z$ is a bounded harmonic function on $\Omega$. Recall the definition of the logarithmic capacity at $z\in\Omega$ relative to $\Omega$:
$$
c_\Omega(z):=\exp \left[\lim_{w\to z} (g_\Omega(w,z)-\log |z-w|)\right].
$$
Thus $\mathcal H_z(z)=\log c_\Omega(z)$.

On the other hand, the reproducing property~\eqref{eq:plurihar-repro} gives
\begin{eqnarray*}
\int_\Omega\log|w-z|\,d\mu_z(w) & = &  \int_\Omega g_\Omega(w,z) d\mu_z(w)-\int_\Omega \mathcal H_z(w) d\mu_z(w)\\
& = & \int_\Omega g_\Omega(w,z) d\mu_z(w)-\log c_\Omega(z).
\end{eqnarray*}
We therefore obtain the following conclusion.

\begin{corollary}
$$
B_0(z;X)=|X|c_\Omega(z)\exp\left(-\int_\Omega g_\Omega(w,z)\,d\mu_z(w)\right).
$$
In particular,
$$
B_0(z;X) > c_\Omega(z) |X|, \quad X\neq 0.
$$
\end{corollary}

\begin{remark}
There is an analogous sharp inequality relating the classical Bergman kernel to logarithmic capacity:
$$
 \pi  K_2(z)\ge c_\Omega(z)^2
$$
$($see~\cite{Blocki}$)$.
\end{remark}

\subsection{The Higher-Dimensional Case}

The key to the proof in the planar case is to factor out the prescribed simple zero. In one complex dimension,
$$
f(z)=0,f'(z)=1 \iff f(w)=(w-z)g(w),g(z)=1.
$$
This factorization converts the extremal problem with a derivative constraint into an extremal problem for point evaluation with the fixed weight $|w-z|^p$, to which the stability estimate for zero-order extremal potentials applies.

When $n\ge2$, the maximal ideal of the ring $\mathcal O_{\mathbb C^n,z}$ of germs of holomorphic functions at $z$,
$$
\mathfrak m_z=(w_1-z_1,\ldots,w_n-z_n),
$$
is not principal. Thus division by a single fixed factor cannot convert derivative constraints into point-evaluation constraints in a uniform way. Combinations and cancellations among several holomorphic coefficients also make the extremal integrals more difficult to compare.

Moreover, the convergence of densities
$$
K_p(z)|m_{p,z}|^p \longrightarrow e^{M_{0,z}}
$$
describes the normalized mass distribution, whereas the derivative constraint also involves the local structure of the zero set near the base point. Dividing an extremal function for the derivative problem by $m_{p,z}$ may introduce poles at the zeros of the denominator. Even if the quotient is holomorphic, uniform control of the corresponding singular logarithmic integrals as $p$ varies is still lacking.

Thus an extension of the planar method to higher dimensions requires a division or extension estimate that both preserves first-order derivative information and precisely controls the difference between the extremal integrals.

\section{Appendix}

\subsection{Proof of Theorem \ref{th:pluripolar}}\label{sec:pluripolar}

We first establish the local extension results needed for the proof. Write $\Delta_r=\{z\in\mathbb C:|z|<r\}$ and $\Delta=\Delta_1$. For a nonempty compact subset $A\Subset V$, let
\[
\widehat A_{\mathcal O(V)}=
\left\{a\in V:|f(a)|\le\sup_A|f|,\quad f\in\mathcal O(V)\right\}.
\]
We shall use the removability of pluripolar sets for locally bounded above plurisubharmonic functions \cite[Chapter I, Theorem (5.24)]{DemaillyBook}: if $A\subset G$ is relatively closed and pluripolar, and $u\in\operatorname{PSH}(G\setminus A)$ is locally bounded above near $A$, then
\begin{equation}\label{eq:polar-removable}
\widetilde u(z)=\begin{cases}
u(z),&z\in G\setminus A,\\
\displaystyle\limsup_{G\setminus A\ni w\to z}u(w),&z\in A
\end{cases}
\quad\in\operatorname{PSH}(G).
\end{equation}
This extension is uniquely determined by its restriction to $G\setminus A$.

\begin{auxlemma}\label{lem:polar-hull}
Let $V\subset\mathbb C^m$ be a Stein domain, and let $A\Subset V$ be a nonempty compact subset. Then, for every $q\in\operatorname{PSH}(V)$,
\begin{equation}\label{eq:polar-hull}
q(a)\le\sup_A q,\qquad a\in\widehat A_{\mathcal O(V)}.
\end{equation}
\end{auxlemma}
\begin{proof}
Put $J=\widehat A_{\mathcal O(V)}$. By the equality of the holomorphic hull and the continuous plurisubharmonic hull on a Stein domain \cite[Section 2]{Forstneric2021}, we have $J\Subset V$, and \eqref{eq:polar-hull} holds for continuous plurisubharmonic functions. Suppose that $q\not\equiv-\infty$. Choose a continuous plurisubharmonic exhaustion $\tau$, and let
\[
t_1>t_0>\max_J\tau,\qquad L_j=\{\tau\le t_j\}\Subset V\quad(j=0,1).
\]
On a fixed neighborhood of $L_1$, take smooth regularizations $q_\delta\downarrow q$ obtained by radial convolution. Put
\[
m_\delta=\min_{L_0}q_\delta,\qquad M_\delta=\max_{L_1}q_\delta,
\]
and choose $c_\delta>0$ such that
\[
c_\delta(t_1-t_0)>M_\delta-m_\delta+2,\qquad
h_\delta=c_\delta(\tau-t_0)+m_\delta-1.
\]
Then $h_\delta<q_\delta$ on $L_0$, and $h_\delta>q_\delta$ on a neighborhood of $\{\tau=t_1\}$. Hence
\[
Q_\delta=\begin{cases}
\max\{q_\delta,h_\delta\},&\tau<t_1,\\
h_\delta,&\tau\ge t_1
\end{cases}
\in\operatorname{PSH}(V)\cap C(V),\qquad Q_\delta|_J=q_\delta|_J.
\]
It follows that
\begin{equation}\label{eq:polar-hull-regularized}
q_\delta(a)=Q_\delta(a)\le\sup_AQ_\delta=\sup_Aq_\delta,\qquad a\in J.
\end{equation}
Choose $\delta_j\downarrow0$. For every real number $c>\sup_Aq$,
\[
A\subset\bigcup_{j\ge1}\{q_{\delta_j}<c\},\qquad
\{q_{\delta_j}<c\}\subset\{q_{\delta_{j+1}}<c\}.
\]
By compactness of $A$, for all sufficiently large $j$ we have $\sup_Aq_{\delta_j}<c$. Thus $\sup_Aq_{\delta_j}\downarrow\sup_Aq$. Letting $j\to\infty$ in \eqref{eq:polar-hull-regularized} proves the assertion. If $q\equiv-\infty$, then \eqref{eq:polar-hull} is immediate.
\end{proof}

\begin{auxlemma}\label{lem:polar-curve}
Let $V\subset\mathbb C^2$ be a bounded domain, let $f\in\mathcal O(V)$ be nonconstant, and put $Y=\{f=c\}$. Suppose that $v:Y\to[0,+\infty)$ is locally the restriction of an ambient plurisubharmonic function and that $\operatorname{supp}_Yv\Subset Y$. Then $v\equiv0$.
\end{auxlemma}
\begin{proof}
If $v(a)=m>0$, choose $\eta>0$ such that
\[
\eta\sup_V\|z\|^2<\frac m2,\qquad q(z)=v(z)+\eta\|z\|^2.
\]
Then $q<m/2$ on $Y\setminus\operatorname{supp}_Yv$, whereas $q(a)\ge m$. Thus $q$ attains a finite maximum at some $b\in Y$. Take a nonconstant analytic curve \cite[Chapter II, Sections 4 and 7]{DemaillyBook}
\[
\gamma:\Delta_\varepsilon\longrightarrow Y,\qquad\gamma(0)=b.
\]
The maximum principle for subharmonic functions implies that $q\circ\gamma$ is constant. However, in the sense of distributions,
\[
0=\Delta(q\circ\gamma)=\Delta(v\circ\gamma)+4\eta\sum_{j=1}^2|\gamma'_j|^2
\ge4\eta\sum_{j=1}^2|\gamma'_j|^2,
\]
and hence $\gamma'\equiv0$, a contradiction.
\end{proof}

For $m\ge2$ and $0<r,s<1$, define the Hartogs figure
\begin{equation}\label{eq:polar-hartogs}
H^m_{r,s}=(\Delta_r^{m-1}\times\Delta)\cup
(\Delta^{m-1}\times\{s<|w|<1\}).
\end{equation}

\begin{auxlemma}\label{lem:polar-two}
Let $S\subset\Delta^2$ be relatively closed and pluripolar, and suppose that $S\cap H^2_{r_1,s}=\varnothing$. Then every $u\in\operatorname{PSH}(\Delta^2\setminus S)$ extends to $\Delta^2$.
\end{auxlemma}
\begin{proof}
Take arbitrary $0<r<r_1<R<1$ and $s<t<1$, and put
\[
G=\{r<|z|<R,\ |w|<t\},
\]
\[
\Gamma_0=\{|z|=r,\ |w|\le t\},\qquad
\Gamma_1=\{r\le|z|\le R,\ |w|=t\}.
\]
Choose $\Gamma_0\cup\Gamma_1\subset N\Subset H^2_{r_1,s}$ with $N$ open, and take $M\in\mathbb R$ such that $u\le M$ on $N$. Choose $\varepsilon_0>0$ satisfying $R+\varepsilon_0<1$ and $t+\varepsilon_0<1$, and set
\[
V=\{r/2<|z|<R+\varepsilon_0,\ |w|<t+\varepsilon_0\},
\]
\[
K=S\cap\overline G,\qquad B=\{|z|=R,\ |w|\le t\},\qquad
J=\widehat{K\cup B}_{\mathcal O(V)}.
\]
Since $V$ is a Stein domain and $K\cup B\Subset V$, we have $J\Subset V$. By Josefson's theorem \cite{Josefson1978}, we can choose $\varphi\in\operatorname{PSH}(V)$ such that
\[
\varphi\not\equiv-\infty,\qquad\varphi|_K=-\infty,\qquad\sup_B\varphi<0.
\]
If $K=\varnothing$, take $\varphi=-1$. The function
\[
\psi(z,w)=\log\frac R{|z|}
\]
is pluriharmonic on $V$, and $\psi+\varepsilon\varphi\le0$ on $K\cup B$. By Lemma~\ref{lem:polar-hull},
\[
\psi(a)+\varepsilon\varphi(a)\le0,\qquad a\in J,\quad\varepsilon>0.
\]
For $a\in J\cap\{\varphi>-\infty\}$, letting $\varepsilon\downarrow0$ gives $\psi(a)\le0$. Since $\psi>0$ on $G$,
\begin{equation}\label{eq:polar-null}
J\cap G\subset\{\varphi=-\infty\},\qquad |J\cap G|=0.
\end{equation}
Fix $a\in G\setminus J$. Choose $f\in\mathcal O(V)$ such that
\[
|f(a)|>\sup_{K\cup B}|f|,\qquad Y=\{f=f(a)\}.
\]
Then $f$ is nonconstant, $a\in Y$, and $Y\cap(K\cup B)=\varnothing$. Define
\[
v(x)=\begin{cases}
\max\{u(x)-M,0\},&x\in Y\cap G,\\
0,&x\in Y\setminus G.
\end{cases}
\]
Since $Y\cap K=\varnothing$, the function $u$ is defined on a neighborhood of $Y\cap\overline G$. Moreover, $Y\cap B=\varnothing$ and $u\le M$ on $N$, so $v$ vanishes near $Y\cap\partial G$. Thus $v$ is locally the restriction of an ambient plurisubharmonic function, and
\[
\operatorname{supp}_Yv\subset Y\cap\overline G\Subset Y.
\]
By Lemma~\ref{lem:polar-curve}, we have $v\equiv0$, and hence $u\le M$ on $G\setminus J$. Together with \eqref{eq:polar-null}, this gives $u\le M$ almost everywhere on $G\setminus S$. For every $B(a,\rho)\Subset G\setminus S$,
\begin{equation}\label{eq:polar-bound}
e^{u(a)}\le\frac1{|B(a,\rho)|}\int_{B(a,\rho)}e^u\,dV\le e^M,
\qquad u(a)\le M.
\end{equation}
Since
\[
S\subset\{|z|\ge r_1,\ |w|\le s\},
\]
every $a\in S$ belongs to some set $G$ as above. By \eqref{eq:polar-bound} and \eqref{eq:polar-removable}, the function $u$ extends to $\Delta^2$.
\end{proof}

\begin{auxlemma}\label{lem:polar-parameter}
Let $T\subset\mathbb C^k$ be a polydisc, put $Q=\Delta^2\times T$, and let $S\subset Q$ be relatively closed and pluripolar, with $S\cap(H^2_{r_1,s}\times T)=\varnothing$. Then every $u\in\operatorname{PSH}(Q\setminus S)$ extends to $Q$.
\end{auxlemma}
\begin{proof}
The case $k=0$ is Lemma~\ref{lem:polar-two}. Suppose that $k\ge1$. By Josefson's theorem, choose
\[
\Phi\in\operatorname{PSH}(Q),\qquad\Phi\not\equiv-\infty,\qquad S\subset\{\Phi=-\infty\}.
\]
Since $\Phi\in L^1_{\mathrm{loc}}(Q)$, Fubini's theorem and a countable exhaustion imply that, for almost every $\zeta\in T$,
\[
\Phi_\zeta:=\Phi(\cdot,\cdot,\zeta)\not\equiv-\infty,\qquad
S_\zeta:=\{(z,w):(z,w,\zeta)\in S\}\subset\{\Phi_\zeta=-\infty\}.
\]
Fix an open polydisc $T_0\Subset T$, and take $G,N$ as in Lemma~\ref{lem:polar-two}. Since $\overline N\times\overline{T_0}\Subset H^2_{r_1,s}\times T$, we can choose $M\in\mathbb R$ such that
\[
u\le M\quad\text{on }N\times T_0.
\]
For almost every $\zeta\in T_0$, apply \eqref{eq:polar-bound} to $u_\zeta=u(\cdot,\cdot,\zeta)$ to obtain
\[
u_\zeta\le M\quad\text{on }G\setminus S_\zeta.
\]
By Fubini's theorem, we have $u\le M$ almost everywhere on $(G\times T_0)\setminus S$. Applying the submean-value inequality in $\mathbb C^{2+k}$, we obtain
\[
u\le M\quad\text{on }(G\times T_0)\setminus S.
\]
Varying $r,R,t,T_0$ and applying \eqref{eq:polar-removable} proves the assertion.
\end{proof}

\begin{auxprop}\label{prop:polar-local}
Let $S\subset\Delta^n$ be relatively closed and pluripolar, where $n\ge2$, and suppose that $S\cap H^n_{r,s}=\varnothing$. Then every $u\in\operatorname{PSH}(\Delta^n\setminus S)$ extends to $\Delta^n$.
\end{auxprop}
\begin{proof}
Put
\[
U_0=\left\{a\in\Delta^n:\exists\text{ open }W\ni a,\ W\subset\Delta^n,
\ \sup_{W\setminus S}u<+\infty\right\},\qquad S_0=\Delta^n\setminus U_0.
\]
Then $S_0\subset S$ is relatively closed and pluripolar. By \eqref{eq:polar-removable}, there exists $u_0\in\operatorname{PSH}(U_0)$ such that $u_0|_{\Delta^n\setminus S}=u$. If the product of a two-dimensional Hartogs figure and a parameter polydisc is contained in $U_0$, then applying Lemma~\ref{lem:polar-parameter} to $S_0$ gives an extension to the full polydisc. Since this extension is locally bounded above, the definition of $U_0$ shows that the full polydisc is also contained in $U_0$.

In the coordinates $(z_1,\ldots,z_{n-1},w)$, put
\[
Q_j=\Delta^j\times\Delta_r^{n-1-j}\times\Delta\quad(0\le j\le n-1),
\]
\[
T_j=\Delta^{j-1}\times\Delta_r^{n-1-j}\quad(1\le j\le n-1).
\]
We have $Q_0\subset H^n_{r,s}\subset U_0$. If $Q_{j-1}\subset U_0$, take $(z_j,w)$ as the two variables and the remaining variables as parameters. Then
\[
(\Delta_r\times\Delta)\times T_j=Q_{j-1}\subset U_0,
\]
\[
(\Delta\times\{s<|w|<1\})\times T_j\subset H^n_{r,s}\subset U_0.
\]
The preceding filling property gives $Q_j\subset U_0$. By induction, $\Delta^n=Q_{n-1}\subset U_0$.
\end{proof}

\begin{auxlemma}\label{lem:polar-map}
Let $X$ be a Stein manifold, and let $(\widehat D,\iota)$ be the envelope of holomorphy of a domain $D$. Then every holomorphic map $f:D\to X$ has a holomorphic extension $\widehat f:\widehat D\to X$.
\end{auxlemma}
\begin{proof}
Take a proper holomorphic embedding $e:X\hookrightarrow\mathbb C^N$ \cite[Theorem 2.1(a)]{Forstneric2017}. Extending $e\circ f$ componentwise, we obtain
\[
F:\widehat D\to\mathbb C^N,\qquad F\circ\iota=e\circ f.
\]
Since $e(X)$ is a closed complex submanifold, $F^{-1}(e(X))$ is a closed analytic subset containing $\iota(D)$. Hence
\[
F^{-1}(e(X))=\widehat D,\qquad\widehat f=e^{-1}\circ F,\qquad\widehat f\circ\iota=f.
\]
\end{proof}

\begin{proof}[Proof of Theorem~\ref{th:pluripolar}]
We first prove that $D$ is connected. If $D=D_1\sqcup D_2$, where $D_1,D_2$ are nonempty open sets, then $b=\mathbf1_{D_1}\in\operatorname{PSH}(D)$. By \eqref{eq:polar-removable}, the function $b$ extends to $\widetilde b\in\operatorname{PSH}(\Omega)$, with $0\le\widetilde b\le1$. The maximum principle gives $\widetilde b\equiv1$, contradicting $b|_{D_2}=0$.

Fix $u\in\operatorname{PSH}(D)$, and put
\begin{equation}\label{eq:polar-U}
U=\left\{a\in\Omega:\exists\text{ an open neighborhood }W\ni a,\ W\subset\Omega,
\ \sup_{W\cap D}u<+\infty\right\},\qquad S=\Omega\setminus U.
\end{equation}
Then $U$ is open, $D\subset U\subset\Omega$, and $S\subset E$ is relatively closed and pluripolar. By \eqref{eq:polar-removable}, there exists
\[
u_U\in\operatorname{PSH}(U),\qquad u_U|_D=u.
\]
Since $D$ is dense in $U$ and connected, $U$ is a domain.

By the Hartogs criterion for pseudoconvexity \cite[Section 2.4]{Vajaitu2000}, it suffices to prove the following implication for every biholomorphic embedding $F$ defined on a neighborhood of $\overline{\Delta^n}$:
\begin{equation}\label{eq:polar-fill}
F(H^n_{r,s})\subset U\quad\Longrightarrow\quad F(\Delta^n)\subset U.
\end{equation}
Suppose that $F(H^n_{r,s})\subset U$. Since $U\subset\Omega$ and $\Omega$ is pseudoconvex,
\[
F(\Delta^n)\subset\Omega.
\]
Thus $S'=F^{-1}(S)\subset\Delta^n$ is relatively closed and pluripolar, and
\[
S'\cap H^n_{r,s}=\varnothing,\qquad u_U\circ F\in\operatorname{PSH}(\Delta^n\setminus S').
\]
By the local extension proposition, $u_U\circ F$ extends to $\widetilde u\in\operatorname{PSH}(\Delta^n)$. For every $\xi\in\Delta^n$, choose an open neighborhood $N\Subset\Delta^n$ of this point. Then
\[
\sup_{F(N)\cap D}u=\sup_{N\cap F^{-1}(D)}\widetilde u<+\infty.
\]
By \eqref{eq:polar-U}, we have $F(\xi)\in U$. This proves \eqref{eq:polar-fill}. Hence $U$ is pseudoconvex and, by the Levi theorem, $U$ is a Stein domain. Apply Lemma~\ref{lem:polar-map} to extend the inclusion map $j:D\hookrightarrow U$ to
\[
J:\widehat D\longrightarrow U,\qquad J\circ\iota=j.
\]
It follows that
\[
\widehat u:=u_U\circ J\in\operatorname{PSH}(\widehat D),\qquad
\widehat u\circ\iota=u_U\circ j=u.
\]
This proves the extension assertion.

Finally, take any $u\in\operatorname{PSH}(D)$ satisfying $\int_D e^u\,dV\le1$. By the preceding result,
\[
\widehat u\in\operatorname{PSH}(\widehat D),\qquad\widehat u\circ\iota=u,\qquad
\int_D e^{\widehat u\circ\iota}=\int_D e^u\le1.
\]
Therefore $\widehat P_D(z)\ge\widehat u(\iota(z))=u(z)$. Taking the supremum over $u$ and using the inequality $\widehat P_D\le P_D$, which follows directly from the definitions, we obtain \eqref{eq:polar-envelope}.
\end{proof}

\subsection{Construction of Counterexamples}\label{sec:counterexamples}

\begin{proof}[Proof of Proposition~\ref{r9:counter33}]
Let $\D=\{w\in\C:|w|<1\}$. For $k\ge1$, set
\[
 a_k=e^{-2^k},\qquad \gamma_k=4^{-k},\qquad
 s_k=\frac14e^{-k4^k},
\]
and define
\[
 \psi_k(w)=\frac2{\pi s_k^2}
 \max\left\{1-\frac{|w-a_k|^2}{s_k^2},0\right\}.
\]
We have $s_k\le a_k/4$ and
\[
 a_{k+1}+s_{k+1}\le\frac54a_k^2<\frac34a_k\le a_k-s_k.
\]
Hence the discs $B(a_k,s_k)$ are pairwise disjoint and contained in $\D\setminus\{0\}$, and
\[
 \int_\D\psi_k\,dA=1.
\]
Set
\[
 W(w)=1+\sum_{k=1}^\infty\psi_k(w).
\]
Since the supports are pairwise disjoint, $W$ is finite everywhere, with $W(0)=1$ and $W\ge1$.
Thus $W$ is lower semicontinuous. On the other hand,
\[
 W(a_k)=1+\frac2{\pi s_k^2}\longrightarrow+\infty,
\]
and every neighborhood of the origin contains all the supports corresponding to sufficiently large $k$. Hence
\[
 \int_{|w|<\varepsilon}W(w) =+\infty\qquad(0<\varepsilon<1).
\]
Define the Hartogs domain
\[
 \Omega=\{(w,\eta)\in\D\times\C:|\eta|^2<W(w)\}.
\]
By the lower semicontinuity of $W$, the set $\Omega$ is open. Each fiber is a disc containing the origin, and the zero section is connected.
Thus $\Omega$ is connected. Since $W\ge1$ and the function is unbounded above, $\Omega$ contains $\D^2$ and is unbounded.

Fix $p>0$. Given $F\in A^p(\Omega)$, let $f(w)=F(w,0)$.
The submean-value inequality gives
\[
 \pi\int_\D|f|^pW
 \le\int_\Omega|F|^p <\infty.
\]
If $f(0)\ne0$, then $|f|$ has a positive lower bound on some neighborhood of the origin, contradicting the divergence of the integral of $W$ over that neighborhood.
Therefore $F(0,0)=0$ for every $F\in A^p(\Omega)$, and hence
\[
 K_{p,\Omega}(0,0)=0\quad(p>0),\qquad K_{0,\Omega}(0,0)=0.
\]

We next obtain a uniform positive lower bound at nearby points. Write
\[
 B_a(w)=\frac{w-a}{1-aw}\quad(0<a<1),
\]
and set
\[
 p_j=2^{-j},\qquad
 n_{j,k}=\left\lceil2^{j-2k}\right\rceil\quad(1\le k\le j),
\]
\[
 f_j(w)=w\prod_{k=1}^j B_{a_k}(w)^{n_{j,k}},\qquad
 F_j(w,\eta)=f_j(w).
\]
Since $|B_a|\le1$ on $\D$, we have $|f_j(w)|\le|w|\le1$.
If $k\le j$ and $w\in\operatorname{supp}\psi_k$, then
\[
 |1-a_kw|\ge1-e^{-2}>\frac12,\qquad |B_{a_k}(w)|\le2s_k<1.
\]
Together with $p_jn_{j,k}\ge\gamma_k$, this gives
\[
 |f_j(w)|^{p_j}\le(2s_k)^{\gamma_k}
 =2^{-4^{-k}}e^{-k}\le e^{-k}.
\]
If $k>j$ and $w\in\operatorname{supp}\psi_k$, then
\[
 |f_j(w)|^{p_j}\le|w|^{p_j}
 \le\left(\frac54a_k\right)^{p_j}
 \le\frac54e^{-2^{k-j}}.
\]
Consequently, since $\int\psi_k =1$,
\begin{align*}
 \int_\D|f_j|^{p_j}W 
 &\le\pi+\sum_{k=1}^j e^{-k}
       +\frac54\sum_{\ell=1}^\infty e^{-2^\ell}\\
 &\le\pi+\frac1{e-1}+\frac5{4(e^2-1)}<\pi+2.
\end{align*}
Thus
\[
 \int_\Omega|F_j|^{p_j} 
 =\pi\int_\D|f_j|^{p_j}W \le\pi(\pi+2),
\]
and in particular, $F_j\in A^{p_j}(\Omega)$.

Fix $0<r<1$. Note that
\[
 |B_{a_k}(-r)|=\frac{r+a_k}{1+ra_k}\ge\max\{r,a_k\}.
\]
Write
\[
 p_jn_{j,k}=\gamma_k+\varepsilon_{j,k},\qquad
 0\le\varepsilon_{j,k}<p_j.
\]
Since $\log r<0$, we have
\begin{align*}
 \log|f_j(-r)|^{p_j}
 &=p_j\log r+\sum_{k=1}^j
   (\gamma_k+\varepsilon_{j,k})\log|B_{a_k}(-r)|\\
 &\ge p_j\log r+\sum_{k=1}^j\gamma_k\log a_k
       +\sum_{k=1}^j\varepsilon_{j,k}\log r\\
 &\ge-\sum_{k=1}^j2^{-k}+(j+1)2^{-j}\log r\\
 &\ge-1+(j+1)2^{-j}\log r.
\end{align*}
Letting $j\to\infty$, we obtain
\[
 \liminf_{j\to\infty}|f_j(-r)|^{p_j}\ge e^{-1}.
\]
By the extremal definition of the kernel,
\[
 K_{p_j,\Omega}(-r,0)
 \ge\frac{|f_j(-r)|^{p_j}}{\int_\Omega|F_j|^{p_j}\,dV}
 \ge\frac{|f_j(-r)|^{p_j}}{\pi(\pi+2)}.
\]
It follows that
\[
 K_{0,\Omega}(-r,0)\ge\limsup_{j\to\infty}K_{p_j,\Omega}(-r,0)
 \ge\frac1{e\pi(\pi+2)}.
\]
This lower bound is independent of $r$, whereas $K_{0,\Omega}(0,0)=0$. Hence $K_{0,\Omega}$ is discontinuous at $(0,0)$.
\end{proof}

\begin{proof}[Proof of Proposition~\ref{prop:converse-pluripolar}]
Let $\Delta=\{\zeta\in\mathbb C:|\zeta|<1\}$, and set
\[
\Omega=\Delta^n,\qquad
A=[0,1)\times\Delta^{n-1},\qquad
X=(\Delta\setminus[0,1))\times\Delta^{n-1}.
\]
Also set
\[
a=\left(-\frac12,0,\ldots,0\right),\qquad
E=A\cup\{a\},\qquad D=X\setminus\{a\}.
\]
Clearly, $\Omega$ is a bounded pseudoconvex domain, and $E$ is relatively closed in $\Omega$ and has Lebesgue measure zero. The slit disc $\Delta\setminus[0,1)$ is connected, so $X$ is connected. Removing a point preserves connectedness, and thus $D=\Omega\setminus E$ is a domain.

We first prove that $E$ is not pluripolar. If $A$ were pluripolar, there would exist a connected neighborhood $V$ of $b=(1/2,0,\ldots,0)$ and a function $\psi\in\operatorname{PSH}(V)$, not identically $-\infty$, such that $\psi|_{A\cap V}\equiv-\infty$. Choose a product polydisc $Q=Q_1\times Q'$ centered at $b$ and contained in $V$, with $Q_1\cap\mathbb R\subset(0,1)$. For each fixed $z'\in Q'$, the function
\[
\zeta\longmapsto\psi(\zeta,z')
\]
is subharmonic or identically $-\infty$ on $Q_1$, and is identically $-\infty$ on the real interval $Q_1\cap\mathbb R$. Since a nondegenerate real interval is not polar, this function must be identically $-\infty$. Thus $\psi\equiv-\infty$ on $Q$, contradicting the local integrability of a nontrivial plurisubharmonic function. Therefore $A$ is not pluripolar, and neither is the larger set $E$.

Next, the planar domain $\Delta\setminus[0,1)$ is a Stein manifold, so $X$ is a Stein domain. Since $n\ge2$, the Hartogs extension theorem gives
\[
\mathcal O(X)|_D=\mathcal O(D).
\]
Therefore $\widehat D=X$, and hence $D\subsetneq\widehat D\subsetneq\Omega$.

We now prove the extension property for plurisubharmonic functions. Given $u\in\operatorname{PSH}(D)$, choose $r>0$ such that $\overline{B(a,2r)}\subset X$. By local boundedness above, there exists a real number $M$ such that
\[
u(w)\le M\qquad\text{when}\qquad
\frac r2\le|w-a|\le\frac{3r}{2}.
\]
For any point $z$ with $0<|z-a|<r/2$, choose $k$ such that $z_k\ne a_k$, and then choose $j\ne k$. The analytic disc
\[
\zeta\longmapsto z+r\zeta e_j,\qquad |\zeta|\le1,
\]
is contained in $D$, and its boundary lies in the compact annulus above. The submean-value inequality gives
\[
u(z)\le\frac1{2\pi}\int_0^{2\pi}u(z+re^{it}e_j)\,dt\le M.
\]
Thus $u$ is locally bounded above near $a$. By the removability of pluripolar sets for locally bounded above plurisubharmonic functions, the function
\[
\widehat u(z)=
\begin{cases}
u(z),&z\in D,\\[2mm]
\displaystyle\limsup_{\substack{w\to a\\w\in D}}u(w),&z=a
\end{cases}
\]
belongs to $\operatorname{PSH}(X)$. Therefore
\[
\operatorname{PSH}(\widehat D)|_D=\operatorname{PSH}(D).
\]
Finally, both $P_D$ and $\widehat P_D$ are defined using integration over $D$, and the preceding equality shows that their admissible families coincide on $D$. Hence $\widehat P_D=P_D$.
\end{proof}

\begin{proof}[Proof of Proposition~\ref{prop:equal-envelopes-no-extension}]
We first consider $n=2$. Let
\[
\Delta=\{\zeta\in\mathbb C:|\zeta|<1\},
\qquad r=\frac15,
\]
and set
\begin{equation}\label{eq:equal-env-domain}
E=\{\zeta\in\Delta:\operatorname{Re}\zeta=0\}
  \times\overline{\Delta_r},
\qquad D_2=\Delta^2\setminus E.
\end{equation}
Let
\[
H_\pm=\{\zeta\in\Delta:\pm\operatorname{Re}\zeta>0\},
\qquad A_r=\{\zeta\in\mathbb C:r<|\zeta|<1\}.
\]
Then
\[
D_2=(H_-\times\Delta)\cup(H_+\times\Delta)
     \cup(\Delta\times A_r).
\]
These three sets are connected and open, and the third intersects each of the first two.
Thus $D_2$ is a bounded domain. The set $E$ has four-dimensional Lebesgue measure zero.

We first determine the envelope of holomorphy of $D_2$. Given $f\in\mathcal O(D_2)$, define on
$\Delta\times\Delta_{1/2}$ the function
\[
F(z_1,z_2)=\frac{1}{2\pi i}
\int_{|\zeta|=1/2}\frac{f(z_1,\zeta)}{\zeta-z_2}\,d\zeta.
\]
The circles of integration lie in $\Delta\times A_r$, so $F$ is holomorphic.
If $\operatorname{Re}z_1\ne0$, then
$\{z_1\}\times\Delta\subset D_2$,
and the Cauchy integral formula gives $F=f$.
By continuity, this equality holds everywhere on
$D_2\cap(\Delta\times\Delta_{1/2})$.
Since
\[
D_2\cup(\Delta\times\Delta_{1/2})=\Delta^2,
\]
the functions $F$ and $f$ glue to a holomorphic function on $\Delta^2$.
Since the bidisc is a domain of holomorphy, we obtain
\begin{equation}\label{eq:equal-env-hull}
\widehat D_2=\Delta^2.
\end{equation}

We next prove the required mean-value inequality. If $v\ge0$ is subharmonic on $\Delta$, then
\begin{equation}\label{eq:equal-env-circle-area}
\frac{1}{2\pi}\int_0^{2\pi}
v\!\left(\frac12e^{i\theta}\right)\,d\theta
\le\frac1\pi\int_\Delta v.
\end{equation}
Indeed, set
\[
m(t)=\frac{1}{2\pi}\int_0^{2\pi}
v(e^{t+i\theta})\,d\theta,\qquad -\infty<t<0.
\]
The rotational average of $v$ is again subharmonic.
The maximum principle on discs shows that $m$ is nondecreasing;
comparison on annuli with harmonic functions of $\log|w|$ shows that $m$ is convex.
Thus there is a supporting line at $t=-1/2$: there exists $c\in\mathbb R$ such that
\[
m(t)\ge m(-1/2)+c(t+1/2),\qquad t<0.
\]
Integration in polar coordinates, together with the identities
\[
\int_{-\infty}^0 2e^{2t}\,dt=1,
\qquad
\int_{-\infty}^0 2te^{2t}\,dt=-\frac12,
\]
gives
\[
\frac1\pi\int_\Delta v\,dA
=\int_{-\infty}^0m(t)\,2e^{2t}\,dt
\ge m(-1/2)\ge m(-\log2).
\]
The last inequality uses $-\log2<-1/2$ and the monotonicity of $m$.
This proves \eqref{eq:equal-env-circle-area};
the inequality also holds when the area integral is $+\infty$.

For $b\in\Delta$, write
\[
\phi_b(w)=\frac{w-b}{1-\bar b w},
\qquad \psi_b=\phi_b^{-1},
\]
and define
\begin{equation}\label{eq:equal-env-disc-density}
d\mu_b(w)
=\frac{(1-|b|^2)^2}{\pi|1-\bar b w|^4}\,dA(w).
\end{equation}
Since
\[
\phi_b'(w)=\frac{1-|b|^2}{(1-\bar b w)^2},
\]
a change of variables gives
\[
\int_\Delta h(w)\,d\mu_b(w)
=\frac1\pi\int_\Delta h(\psi_b(\zeta))\,dA(\zeta).
\]
In particular, $\mu_b(\Delta)=1$.
Let $\alpha_b$ be the probability measure on a circle determined by
\[
\int_\Delta h\,d\alpha_b
=\frac{1}{2\pi}\int_0^{2\pi}
h\!\left(\psi_b\!\left(\frac12e^{i\theta}\right)\right)\,d\theta.
\]
Applying the submean-value inequality and \eqref{eq:equal-env-circle-area}
to $h\circ\psi_b$, we see that every nonnegative subharmonic function $h$ satisfies
\begin{equation}\label{eq:equal-env-disc-comparison}
h(b)\le\int_\Delta h\,d\alpha_b
\le\int_\Delta h\,d\mu_b.
\end{equation}

If $|b|\le r$, then for every $|w|\le r$ we have
\[
|\phi_b(w)|
\le\frac{|w|+|b|}{1-|b||w|}
\le\frac{2r}{1-r^2}
=\frac5{12}<\frac12.
\]
Since $\alpha_b$ is supported on the circle
$\Gamma_b=\{w\in\Delta:|\phi_b(w)|=1/2\}$,
we obtain
\begin{equation}\label{eq:equal-env-circle-support}
|b|\le r\quad\Longrightarrow\quad
\operatorname{supp}\alpha_b\subset A_r.
\end{equation}

We now prove that for every $(a,b)\in D_2$ and every nonnegative function
$v\in\operatorname{PSH}(D_2)$,
\begin{equation}\label{eq:equal-env-product-mean}
v(a,b)\le
\int_{D_2}v(w_1,w_2)\,
d\mu_a(w_1)\,d\mu_b(w_2).
\end{equation}

If $|b|>r$, then $\Delta\times\{b\}\subset D_2$,
and \eqref{eq:equal-env-disc-comparison} gives
\[
v(a,b)\le\int_\Delta v(s,b)\,d\mu_a(s).
\]
Since $\mu_a$ is absolutely continuous with respect to area measure, for $\mu_a$-almost every $s$
we have $\operatorname{Re}s\ne0$, and hence
$\{s\}\times\Delta\subset D_2$. Thus
\[
v(s,b)\le\int_\Delta v(s,t)\,d\mu_b(t).
\]
Integrating once more gives \eqref{eq:equal-env-product-mean}.

If $|b|\le r$, then $(a,b)\in D_2$ implies
$\operatorname{Re}a\ne0$. First apply \eqref{eq:equal-env-disc-comparison} on the full fiber
$\{a\}\times\Delta$:
\[
v(a,b)\le\int_\Delta v(a,t)\,d\alpha_b(t).
\]
By \eqref{eq:equal-env-circle-support}, for every $t$ in the support of $\alpha_b$,
we have $\Delta\times\{t\}\subset D_2$, and hence
\[
v(a,t)\le\int_\Delta v(s,t)\,d\mu_a(s).
\]
Finally, for $\mu_a$-almost every $s$,
the function $t\mapsto v(s,t)$ is subharmonic on all of $\Delta$.
Another application of \eqref{eq:equal-env-disc-comparison} gives
\[
\int_\Delta v(s,t)\,d\alpha_b(t)
\le\int_\Delta v(s,t)\,d\mu_b(t).
\]
Combining these inequalities and interchanging the integrals by Tonelli's theorem, we obtain
\[
\begin{aligned}
v(a,b)
&\le\int_\Delta\int_\Delta
v(s,t)\,d\mu_a(s)\,d\alpha_b(t)\\
&=\int_\Delta\int_\Delta
v(s,t)\,d\alpha_b(t)\,d\mu_a(s)\\
&\le\int_\Delta\int_\Delta
v(s,t)\,d\mu_b(t)\,d\mu_a(s).
\end{aligned}
\]
Since $v\ge0$, all these integrals and changes in the order of integration are valid.
This proves \eqref{eq:equal-env-product-mean}.

Fix $z=(a,b)\in D_2$, and define
\[
\rho_z(w)=
\frac{(1-|a|^2)^2(1-|b|^2)^2}
{\pi^2|1-\bar a w_1|^4|1-\bar b w_2|^4},
\qquad M_z(w)=\log\rho_z(w).
\]
The functions $1-\bar a w_1$ and $1-\bar b w_2$
are nonvanishing on $\Delta^2$, so $M_z$ is pluriharmonic on all of $\Delta^2$.
Moreover,
\[
d\mu_a(w_1)\,d\mu_b(w_2)=e^{M_z(w)}\,dV(w),
\qquad
\int_{D_2}e^{M_z}\,dV=1,
\]
and
\begin{equation}\label{eq:equal-env-diagonal}
M_z(z)=-2\log\pi
       -2\log(1-|a|^2)-2\log(1-|b|^2).
\end{equation}
Thus $M_z|_{D_2}$ is admissible in the definition of $\widehat P_{D_2}(z)$,
and hence
\[
\widehat P_{D_2}(z)\ge M_z(z).
\]

On the other hand, let $\varphi\in\operatorname{PSH}(D_2)$
satisfy $\int_{D_2}e^\varphi\,dV\le1$.
Since $M_z$ is pluriharmonic,
$v=e^{\varphi-M_z}$ is a nonnegative plurisubharmonic function.
Applying \eqref{eq:equal-env-product-mean} to this function, we obtain
\[
\begin{aligned}
e^{\varphi(z)-M_z(z)}
&\le\int_{D_2}e^{\varphi(w)-M_z(w)}
\,d\mu_a(w_1)\,d\mu_b(w_2)\\
&=\int_{D_2}e^{\varphi}
\le1.
\end{aligned}
\]
Thus $\varphi(z)\le M_z(z)$. Taking the supremum over $\varphi$ and using
$\widehat P_{D_2}\le P_{D_2}$, we obtain
\[
M_z(z)\le\widehat P_{D_2}(z)
\le P_{D_2}(z)\le M_z(z).
\]
It follows that
\[
P_{D_2}(z)=\widehat P_{D_2}(z)=M_z(z),
\]
which proves \eqref{eq:equal-env-explicit} when $n=2$.

We now construct a function that does not extend. On the open cover above, define
\[
u(z_1,z_2)=
\begin{cases}
\max\{\log(5|z_2|),\,0\},
  &(z_1,z_2)\in H_-\times\Delta,\\[1mm]
\max\{\log(5|z_2|),\,-1\},
  &(z_1,z_2)\in H_+\times\Delta,\\[1mm]
\log(5|z_2|),
  &(z_1,z_2)\in\Delta\times A_r.
\end{cases}
\]
Here we use the convention $\log0=-\infty$.
On the overlaps, $|z_2|>r$, so $\log(5|z_2|)>0$,
and the three expressions agree. Each branch is continuous and plurisubharmonic, and hence
\[
u\in\operatorname{PSH}(D_2)\cap C(D_2),
\qquad -1\le u\le\log5.
\]
If $u$ had an extension $\widetilde u\in\operatorname{PSH}(\Delta^2)$,
then
\[
h(\zeta)=\widetilde u(\zeta,0)
\]
would be subharmonic on $\Delta$ and satisfy
\[
h(\zeta)=0\quad(\operatorname{Re}\zeta<0),
\qquad
h(\zeta)=-1\quad(\operatorname{Re}\zeta>0).
\]
Upper semicontinuity gives $h(0)\ge0$.
On the other hand, for every $0<s<1$, apart from two points on the circle,
the function takes the values $0$ and $-1$ on the left and right semicircles, respectively.
Thus the submean-value inequality gives
\[
h(0)\le\frac1{2\pi}\int_0^{2\pi}
h(se^{i\theta})\,d\theta=-\frac12,
\]
a contradiction. Hence $u$ does not extend to $\widehat D_2=\Delta^2$.

Finally, suppose that $n>2$, and set
\[
D=D_2\times\Delta^{n-2}.
\]
Treating the remaining variables as parameters in the preceding Cauchy integral,
we obtain $\widehat D=\Delta^n$.
Applying \eqref{eq:equal-env-product-mean} to the first two variables
and then \eqref{eq:equal-env-disc-comparison} to each remaining variable,
we find that every nonnegative $v\in\operatorname{PSH}(D)$ satisfies
\[
v(z)\le\int_D v(w)\prod_{j=1}^{n}d\mu_{z_j}(w_j).
\]
Set
\[
M_z^{(n)}(w)
=\log\left(
\prod_{j=1}^{n}
\frac{(1-|z_j|^2)^2}
{\pi|1-\bar z_jw_j|^4}
\right).
\]
This function is pluriharmonic on $\Delta^n$,
satisfies $\int_D e^{M_z^{(n)}}\,dV=1$, and has diagonal value
\[
M_z^{(n)}(z)
=-n\log\pi-2\sum_{j=1}^{n}\log(1-|z_j|^2).
\]
Repeating the preceding argument for $e^{\varphi-M_z^{(n)}}$
gives \eqref{eq:equal-env-explicit}.
Viewing the two-dimensional function $u$ as a function independent of the remaining variables
gives a bounded continuous plurisubharmonic function on $D$.
If this function extended to $\Delta^n$,
its restriction to $z_3=\cdots=z_n=0$ would give an extension of $u$ to $\Delta^2$,
contradicting the two-dimensional case.
\end{proof}

\begin{proof}[Proof of Proposition~\ref{prop:PvsPhat}]

 Let $n\ge2$, and set
\begin{equation}\label{eq:ambientball}
  \Omega:=2\mathbb B^n=\{z\in\mathbb C^n:|z|<2\}.
\end{equation}
Write
\[
  e_1=(1,0,\ldots,0),
  \quad
  a=-e_1.
\]
Choose a relatively open cap on the unit sphere near $e_1$,
\begin{equation}\label{eq:cap}
  U:=\left\{\zeta\in\partial\mathbb B^n:
  |\zeta-e_1|<\frac14\right\},
\end{equation}
and define
\begin{equation}\label{eq:EandD}
  E:=\partial\mathbb B^n\setminus U,
  \qquad
  D:=\Omega\setminus E.
\end{equation}
Clearly, $E$ is a compact subset of $\Omega$ of measure zero. Thus $D$ is a domain. The classical Hartogs extension theorem gives
$
  \widehat D=\Omega.
$

For every $\psi\in{\rm PSH}(\Omega)$, we have
\[
  \int_D e^\psi
  =
  \int_\Omega e^\psi.
\]
Thus the admissible families defining $\widehat P_D$ and $P_\Omega$ are identical, and hence
\begin{equation}\label{eq:phat=Pambient}
  \widehat P_D=P_\Omega
  \qquad\text{on\  }D.
\end{equation}

On $\mathbb B^n$, set
\begin{equation}\label{eq:hdef}
  h(z)
  :=
  \log\left|\frac{1-z_1}{2}\right|.
\end{equation}
This defines a negative pluriharmonic function.
Fix
$
  0<\alpha<1.
$
Then
\begin{equation}\label{eq:udef}
  u_\alpha(z)
  :=
  -\alpha\log\bigl(-h(z)\bigr) \in {\rm PSH}(\mathbb B^n)
\end{equation}
and
\begin{equation}\label{eq:ublowup}
  u_\alpha(z)\longrightarrow+\infty\quad (z\to a=-e_1).
\end{equation}
On the other hand, it is easy to see that
$
  u_\alpha<C
$
on the intersection of $\mathbb B^n$ with a two-sided neighborhood of $U$.
Thus
\begin{equation}\label{eq:Phidef}
  {\Phi}(z)
  :=
  \begin{cases}
    \max\{u_\alpha(z),C\},&z\in\mathbb B^n,\\[1mm]
    C,&z\in D\setminus\mathbb B^n
  \end{cases}
\end{equation}
defines a plurisubharmonic function on $D$.

We now verify exponential integrability. Near $a$, the function $h$ is smooth and $\,d h(a)\ne0$, so $t=-h$ can be used as a local real coordinate. Since $0<\alpha<1$,
\begin{equation}\label{eq:integrabilitylocal}
  \int_{D\cap V_a}e^{\Phi}
  \lesssim
  \int_0^\varepsilon t^{-\alpha}\,d t
  <\infty.
\end{equation}
On the rest of $D$, the function ${\Phi}$ is bounded above, and $D$ is bounded. Therefore
\begin{equation}\label{eq:Ialpha}
  I_\alpha:=\int_D e^{\Phi}<\infty.
\end{equation}
Set
$
  \varphi:={\Phi}-\log I_\alpha.
$
Then
\[
  \varphi\in{\rm PSH}(D),
  \quad
  \int_D e^\varphi=1.
\]
Thus $\varphi$ is an admissible function for $P_D$, and hence
$
  P_D(z)\ge\varphi(z).
$
Combining this with \eqref{eq:ublowup} gives
\begin{equation}\label{eq:PDblowup}
  P_D(z)\longrightarrow+\infty,
  \qquad
  z\to a,\quad z\in\mathbb B^n.
\end{equation}

On the other hand,
for every admissible function satisfying
\[
  \psi\in {\rm PSH}(\Omega),
  \quad
  \int_\Omega e^\psi \le1
\]
the submean-value inequality gives
\begin{equation}\label{eq:meanbound}
  e^{\psi(z)}
  \le
  \frac{1}{|B(z,\delta_\Omega(z))|},
  \qquad
  \delta_\Omega(z):={\rm dist}(z,\partial\Omega).
\end{equation}
Thus $P_\Omega$ is uniformly bounded above on a neighborhood of $a$. By \eqref{eq:phat=Pambient}, the same holds for $\widehat P_D$ on that neighborhood.

Consequently, for all $z\in D\cap\mathbb B^n$ sufficiently close to $a$, we have
$
  \widehat P_D(z)<P_D(z).
$
 \end{proof}

\begin{proof}[Proof of Proposition~\ref{r9:counter58}]
Let $\D=\{w\in\C:|w|<1\}$, $a=i/2$, and set
\[
 D_+=\D\setminus[0,1),\qquad D_-=\D\setminus(-1,0].
\]
Let
\[
 U=\{t\in\C:|t|<1,\ \operatorname{Im}t>0\},\qquad
 H(t)=-t-\frac1t.
\]
The map $H$ is a biholomorphism from $U$ onto the upper half-plane. On $D_\pm$, choose the respective branches of the square root satisfying
\[
 t_\pm(w)^2=\pm w,\qquad \operatorname{Im}t_\pm(w)>0
\]
and write
\[
 A_\pm=H(t_\pm(a))=\mp\frac32+\frac i2,\qquad
 g_\pm(w)=\frac{H(t_\pm(w))-A_\pm}
                  {H(t_\pm(w))-\overline{A_\pm}}.
\]
Then $g_\pm:D_\pm\to\D$ are biholomorphic maps with $g_\pm(a)=0$.
On $D_\pm$, define
\[
 q_\pm(w)=\frac5\pi(1-|g_\pm(w)|^2)^4|g'_\pm(w)|^2,
\]
and extend each function by zero on its slit. The submean-value inequality gives
\[
 \int_\D q_\pm\,dA=1,\qquad
 h(a)\le\int_{D_\pm}h(w)q_\pm(w)\,dA(w)
\]
for every nonnegative subharmonic function $h$ on $D_\pm$. Here we have used
\[
 \frac5\pi\int_\D(1-|\tau|^2)^4\,dA(\tau)=1.
\]
Set
\[
 W(w)=\frac{q_+(w)+q_-(w)}{2|w|}\quad(w\ne0),\qquad W(0)=1.
\]
We verify that $W$ is positive, bounded, and lower semicontinuous. Write
\[
 Q_\pm(t)=t^2+\overline{A_\pm}t+1.
\]
A direct calculation gives
\[
 \frac{q_\pm(w)}{|w|}
 =\frac{20}\pi
 \left(\frac{\operatorname{Im}t_\pm(w)}{|t_\pm(w)|}\right)^4
 \frac{(1-|t_\pm(w)|^2)^4|1-t_\pm(w)^2|^2}
      {|Q_\pm(t_\pm(w))|^{12}}.
\]
The polynomials $Q_\pm$ have no zeros on $\overline U$: for $t\ne0$, the equation
$Q_\pm(t)=0$ is equivalent to $H(t)=\overline{A_\pm}$, whereas $H$ takes values in the upper half-plane on $U$
and is real-valued on $\partial U\setminus\{0\}$. Also, $Q_\pm(0)=1$.
Thus the expressions above are bounded and tend continuously to zero at the nonzero points of the respective slits.
Since $D_+\cup D_-=\D\setminus\{0\}$, the function $W$ is continuous and strictly positive on $\D\setminus\{0\}$.

As $w=re^{i\theta}\to0$, the preceding formula gives
\[
 W(re^{i\theta})
 =\frac{10}\pi\left(\sin^4\frac\theta2+\cos^4\frac\theta2\right)+O(\sqrt r),
\]
with an error uniform in $\theta$. Hence
\[
 \liminf_{w\to0}W(w)\ge\frac5\pi>W(0).
\]
Thus $W$ is positive, bounded, and lower semicontinuous on $\D$. Moreover,
\[
 \int_\D|w|W(w)\,dA(w)=1.
\]
Define
\[
 \Omega=\{(w,\eta)\in\D\times\C:|\eta|^2<W(w)\}.
\]
By the properties of $W$, the set $\Omega$ is bounded and open. Each fiber is a disc containing the origin, and the zero section is connected.
Thus $\Omega$ is connected. Clearly, $(0,0),Z_*=(a,0)\in\Omega$.

For every $v\in\operatorname{SH}(\D)$, the function $e^{v-\log|w|}$ is nonnegative and subharmonic on $D_\pm$.
Therefore
\[
 \int_\D e^vW\,dA
 =\frac12\sum_\pm\int_{D_\pm}e^{v(w)-\log|w|}q_\pm(w)\,dA(w)
 \ge\frac{e^{v(a)}}{|a|}=2e^{v(a)}.
\]
For any $\varphi\in\operatorname{PSH}(\Omega)$, first apply the submean-value inequality on the $\eta$-fibers,
and then apply the preceding inequality to $v(w)=\varphi(w,0)$, to obtain
\[
 \int_\Omega e^\varphi\,dV
 \ge\pi\int_\D e^{\varphi(w,0)}W(w)\,dA(w)
 \ge2\pi e^{\varphi(Z_*)}.
\]
The inequality is immediate when $\varphi(Z_*)=-\infty$.

On the other hand, set
\[
 M(w,\eta)=\log|w|-\log\pi.
\]
The first coordinate function extends holomorphically to the envelope of holomorphy of $\Omega$, so
$M\in\mathcal P_{\mathrm{ext}}(\Omega)$. Moreover,
\[
 \int_\Omega e^M\,dV=\int_\D|w|W(w)\,dA(w)=1,\qquad
 M(Z_*)=-\log(2\pi).
\]
By the preceding extremal inequality and the uniqueness of the extremal potential,
\[
 K_{0,\Omega}(Z_*)=\frac1{2\pi},\qquad M_{0,Z_*}=M.
\]
Since $\Omega$ contains a polydisc about the origin, $\log|w|$ is essentially unbounded below on that polydisc.
Hence $M_{0,Z_*}\notin L^\infty_{\mathrm{loc}}(\Omega)$.
\end{proof}

\medskip

{\bf Acknowledgments.} The authors thank ChatGPT 6 Astra for helpful assistance in exploring some proof strategies and calculations, {especially for construction of counterexamples}. The authors also used Codex for language editing during the preparation and revision of the manuscript. They have reviewed and verified all material used and take ultimate responsibility for all arguments and conclusions in this paper and for its compliance with standards of academic integrity.

\end{document}